\documentclass{article}
\usepackage{amsmath,amsthm,amssymb}
\usepackage{tikz}
\usepackage[margin=1in]{geometry}
\newcommand{\Hb}{{\underline{\mathcal H}}}
\newcommand{\Lb}{{\underline{L}}}
\newcommand{\tv}{{\widetilde{v}}}
\newcommand{\dd}{\mathrm{d}}
\newcommand{\dvol}{\dd\mathrm{vol}_g}
\newcommand{\anggrad}{{\nabla_{S^2}}}
\newcommand{\Proj}{{\mathcal P}}
\newcommand{\src}{{\mathcal N}}
\DeclareMathOperator{\divg}{div}
\newtheorem{thm}{Theorem}
\newtheorem{Prop}{Proposition}[section]
\newtheorem{Lem}{Lemma}[section]
\newtheorem{Remark}{Remark}[section]
\allowdisplaybreaks

\theoremstyle{definition}
\newtheorem{definition}{Definition}

\begin{document}

\title{Sharp pointwise decay for defocusing semilinear waves
on~Schwarzschild spacetime}
\author{He Mei, Dongyi Wei and Shiwu Yang}

\date{}

\maketitle

\begin{abstract}
We prove sharp pointwise decay estimates for the defocusing
semilinear wave equation $\Box_g\phi=|\phi|^{p-1}\phi$ on
Schwarzschild spacetime of mass $M>0$, for
$\frac{1+\sqrt{17}}{2}<p<5$. The estimates hold for smooth,
compactly supported initial data of arbitrary size. At fixed radius
and along the event horizon the optimal decay exponent is
$\min\{p-1,3\}$. Thus for $4\leq p<5$ we recover the rate in
Price's law. For $r>5M$ the sharp bound at large retarded time $u$
is $|\phi|\lesssim v^{-1}u^{-\min\{p-2,2\}}$, where $v$ is the
advanced time. We derive the upper bounds using $r$-weighted energy
estimates and commutation with a weighted outgoing null vector field.
For spherically symmetric solutions we compute the leading coefficient
from the radiation field. For each $p$ we construct arbitrarily small
data for which this coefficient is nonzero and both bounds are attained.
\end{abstract}

\section{Introduction}

We study the pointwise decay of real-valued solutions to the
energy-subcritical defocusing semilinear wave equation
\begin{equation}
  \label{maineq}
  \Box_g\phi=|\phi|^{p-1}\phi,\quad 1<p<5,
\end{equation}
on Schwarzschild spacetime, including the event horizon and a
neighborhood inside it. In the exterior $r>2M$ the metric in
Schwarzschild coordinates $(t,r,\omega)$ is
\[
 g=-D\,\dd t^2+D^{-1}\,\dd r^2+r^2\,\dd\omega^2,\qquad
 D=1-\mu,\qquad \mu=\frac{2M}{r}.
\]
Here $M>0$ is the mass of the black hole. We write $\dd\omega^2$ for the standard metric on $S^2$. The Schwarzschild metric is a stationary solution of the vacuum
Einstein equations. As in the proof of the nonlinear stability of
Minkowski spacetime by Christodoulou and Klainerman
\cite{Klainerman93:Mink}, a key step in the study of black hole
stability is to obtain decay estimates for waves. For results on
stability and related wave equations, see
\cite{Igor19:linStab:Schwarz,Dafermos21:Stab:Schwarz,Dafermos22:qusilinear,Klainerman2020:polarized,Klainerman2023:small,Klainerman22:Stab:Kerr}.

For the linear wave equation on Schwarzschild spacetime, Kay and Wald
\cite{Wald87:Schwarz} proved uniform boundedness. Dafermos and
Rodnianski \cite{dafermos-redshift} proved polynomial decay, and Luk
\cite{improvLuk} improved the pointwise decay estimate along the event
horizon. For generic compactly supported data, Price's law
\cite{price72:redshift} predicts $t^{-3}$ decay at fixed $r>2M$.
Along the event horizon the corresponding rate is $v^{-3}$ in
advanced time \cite{Stefanos18:Latetime}.
For decay estimates, see \cite{Soffer11:Price:Schwarz,Tataru12:price,Tataru13:localdecay}.
For precise late-time asymptotics, see also
\cite{Hintz:price,Masy21:Price:spins}.
For linear waves on Kerr spacetimes, see
\cite{Blue:hiddensymmetry,Igor11:bd:smallKerr,Igor:wave:kerr:ful}
and the references therein.

For the defocusing semilinear wave equation on Minkowski spacetime,
the decay rate depends on the power $p$ of the nonlinearity. The last
two authors studied this dependence in
\cite{wei-yang:NLW:ptdecay:smallpower,yang:scattering:NLW,yang:NLW:ptdecay:3D}.
On Schwarzschild and subextremal Reissner--Nordstr\"om backgrounds, Dafermos
and Rodnianski \cite{dafermos-nws-2005} proved global existence in
the exterior and the bound $|\phi|\lesssim v^{-1}$ at large $v$ for small,
compactly supported, spherically symmetric data when $p>4$.
On slowly rotating Kerr spacetimes, Tohaneanu \cite{Mihai22:NW:Kerr}
proved pointwise decay for small, compactly supported data and integer
powers $p\geq3$. On a class of stationary, asymptotically flat
spacetimes, Looi and Xiong \cite{looi-nw} derived late-time expansions
for global solutions of $\Box_g\phi=a(t_*,x)\phi^p$ with integer $p\geq3$.
On compact spatial sets these expansions may contain a $t_*^{-2}$ term
for $p=3$ and a $t_*^{-3}$ term for $p\geq4$.
For a class of nonlinear waves on asymptotically flat spacetimes in odd
spatial dimensions, Luk and Oh \cite{LukOh24:tails} derived late-time tails
from the limits of higher radiation fields at future null infinity.
On~Schwarzschild~spacetime, Gajic and Kehrberger
\cite[Theorems~4.3 and~4.4]{GajicKehrberger25:tails} used time integrals
to derive precise asymptotics for small-data solutions of
$\Box_g\phi=\phi^3$ and $\Box_g\phi=\phi^4$ under an a priori decay assumption.
Related work on
Maxwell's equations and other wave equations on Schwarzschild and
Kerr spacetimes includes
\cite{Blue16:Max:Schwarz,Blue:energybound:smallKerr,Blue08:Max:Schwarz,Igor19:decay:Teuko:smKerr,Jinhua22:NW:Schwarz,Lai23:Strauss:Schwarz,Sogge14:Strauss:Kerr,Mihai18:NW:Schwarz,Luk13:NW:Kerr,Volker13:LSchw}.

In \cite{Mei-Wei-Yang:SW:Sch} we proved pointwise decay for
\eqref{maineq} with large initial data. Here we determine the optimal
rates for every real $p$ in the range $\frac{1+\sqrt{17}}{2}<p<5$.
At fixed $r>2M$ the sharp rate is $t^{1-p}$ for $p<4$ and $t^{-3}$
for $p\geq4$. For spherically symmetric solutions, the two terms
on the right of the equation for $r\phi$ carry the factors
$2MDr^{-3}$ and $Dr^{1-p}$. Their powers of $r$ agree at $p=4$.

We first introduce the coordinates and energy fluxes needed to
state the upper bounds and the corresponding sharpness result.

\subsection{Coordinates and foliations}\label{def1}

We use spacelike slices near the event horizon and outgoing null
hypersurfaces at large $r$. To describe how they fit together, we
introduce the Regge--Wheeler tortoise coordinate
\[
 r^*=r-3M+2M\log\frac{r-2M}{M},\qquad
 \dd r^*=D^{-1}\,\dd r,
\]
and the double null coordinates
\[
 u=\tfrac12(t-r^*),\qquad v=\tfrac12(t+r^*).
\]
We call $u$ and $v$ the retarded and advanced times, respectively.
The metric takes the form
\begin{equation*}
 g=-4D\,\dd v^{2}+4\,\dd v\,\dd r+r^2\,\dd\omega^2
 =-4D\,\dd u\,\dd v+r^2\,\dd\omega^2.
\end{equation*}
In particular, the coordinates $(v,r,\omega)$ are regular across
the event horizon.

To obtain spacelike slices that cross the horizon, we follow
\cite{Tataru10:Strich:Schwarz}. Fix $0<r_0<2M$ close to $2M$ and
choose a smooth function $\lambda(r)$ on $[r_0,\infty)$ such that
\[
 \lambda'(r)>0,\quad 2-D\lambda'(r)>0,\quad
 \lambda(r)\geq r^*\quad(r>2M),
\]
with $\lambda(r)=r^*$ when $r\geq \frac{5}{2}M$. Define
\[
 \tv=2v-\lambda(r).
\]
Then $\tv=t$ for $r\geq \frac{5}{2}M$. In the coordinates $(\tv,r,\omega)$,
\begin{align*}
  g={}&-D\,\dd\tv^2+2\Big(1-D\lambda'(r)\Big)\,\dd\tv\,\dd r
  +\Big(2\lambda'(r)-D\lambda'(r)^2\Big)\,\dd r^2+r^2\,\dd\omega^2.
\end{align*}
The vector field $T=\partial_{\tv}$ is Killing, and the conditions on
$\lambda'$ make the level sets of $\tv$ spacelike. In the exterior,
$T=\partial_t$. In the $(u,v)$ coordinates we use
\[
 L=\partial_v=\partial_t+\partial_{r^*},\qquad
 \Lb=\partial_u=\partial_t-\partial_{r^*},\qquad 2T=L+\Lb .
\]
Here $\partial_v$ is taken at fixed $u$ and $\partial_u$ at fixed $v$.
In particular, $Lr=D$ and $\Lb r=-D$. The spacetime volume form is
$\dvol=r^2\,\dd r\,\dd\tv\,\dd\omega$. For $r>2M$ we also have
\[
 \dvol=r^2\,\dd r\,\dd t\,\dd\omega
 =Dr^2\,\dd r^*\,\dd t\,\dd\omega
 =2Dr^2\,\dd u\,\dd v\,\dd\omega .
\]

We study the solution in the region
\begin{equation*}
  \mathcal M=\{\tv\geq 0,\quad r\geq r_0\}.
\end{equation*}
The spacelike slices $\widetilde\Sigma_s=\{\tv=s\}\cap\mathcal M$,
$s\geq0$, foliate this region.

For the estimates at large $r$, choose $R>\max\{1,5M\}$ large enough
that the initial data on $\widetilde\Sigma_0$ are supported in
$\{r<R\}$. Set $R^*=r^*(R)$ and $u_0=-R^*/2$. For $u\geq u_0$,
define the outgoing null hypersurface
\[
 \mathcal H_u=\{t-r^*=2u,\ r\geq R\}.
\]
It meets $r=R$ at $\tv=2u+R^*$. We set
\[
 \Sigma_u=\big(\widetilde\Sigma_{2u+R^*}\cap\{r_0\leq r\leq R\}\big)
 \cup\mathcal H_u .
\]
The label $u$ equals $(\tv-R^*)/2$ on the spacelike part of
$\Sigma_u$ and the retarded time on $\mathcal H_u$. In the pointwise
bounds of Theorems~\ref{thm:pointwise-decay} and~\ref{thm:sharp},
$u,v$ are the null coordinates for $r>5M$.
By finite speed of propagation, $\phi$ vanishes for $r\geq R$ and
$u\leq u_0$, in particular on $\mathcal H_{u_0}$.
For the incoming null hypersurfaces we write
\[
 \Hb_v=\{t+r^*=2v,\ r\geq R,\ \tv\geq0\},\qquad
 \Hb_v^{u_1,u_2}=\Hb_v\cap\{u_1\leq u\leq u_2\}.
\]
Let $\mathcal D_{u_1,u_2}$ be the region between $\Sigma_{u_1}$ and $\Sigma_{u_2}$.
The figure shows $\Sigma_u$, the initial cone $\mathcal H_{u_0}$
and an incoming null hypersurface $\Hb_v$.
\begin{center}
 \begin{tikzpicture}[scale=0.8]
  \draw[->] (0,0) node[below]{$r_0$} -- (7,0) node[below]{$r$};
  \draw[->] (0,0) -- (0,5) node[right]{$\tv$};
  \fill (0.55,0) node[below]{$2M$} circle (1.6pt);
  \fill (1.35,0) node[below]{$3M$} circle (1.6pt);
  \fill (2.5,0) node[below]{$R$} circle (1.6pt);
  \draw[dotted] (2.5,0) -- (2.5,4.6);
  \draw (2.5,0) -- (6.8,4.3) node[right]{$\mathcal H_{u_0}$};
  \draw (0,2) -- (2.5,2) -- (5.5,5);
  \draw (2.5,4) -- (6.5,0);
  \node at (6.15,1.05) {$\Hb_v$};
  \node at (1.3,2.25) {$\Sigma_u$};
  \node at (4.4,4.5) {$\mathcal H_u$};
\end{tikzpicture}
\end{center}

We use $\anggrad$ and $\Delta_{S^2}$ for the gradient and Laplacian
on the unit sphere. Thus the squared norm of the angular derivative
on a sphere of radius $r$ is $r^{-2}|\anggrad\psi|^2$. On
$\widetilde\Sigma_s$ we write
\[
 |\partial\psi|^2=|T\psi|^2+|(\partial_r)_{\tv}\psi|^2+r^{-2}|\anggrad\psi|^2,
\]
where $(\partial_r)_{\tv}$ denotes differentiation at fixed $\tv$ and $\omega$.
We define the energy fluxes by
\begin{align*}
 E[\psi](\widetilde\Sigma_s)
 &=\int_{\widetilde\Sigma_s}\big(r^2|\partial\psi|^2+|\psi|^2\big)\,\dd r\,\dd\omega,\\
 E[\psi](\mathcal H_u)
 &=\int_{\mathcal H_u}\big(r^2|L\psi|^2+|\anggrad\psi|^2+|\psi|^2\big)\,\dd v\,\dd\omega,\\
 E[\psi](\Hb_v)
 &=\int_{\Hb_v}\big(r^2|\Lb\psi|^2+|\anggrad\psi|^2+|\psi|^2\big)\,\dd u\,\dd\omega .
\end{align*}
The flux through $\Sigma_u$ is the sum of the fluxes through its two parts.
On $\mathcal H_u$ we have $\dd r=D\,\dd v$ and $D\simeq1$.

Write $\mathbf x=r\omega=(x_1,x_2,x_3)$ and
$\Omega_{ij}=x_i\partial_{x_j}-x_j\partial_{x_i}$ for $1\leq i<j\leq3$.
Let $\Omega=\{\Omega_{12},\Omega_{13},\Omega_{23}\}$ and
$\Gamma=\{T\}\cup\Omega$. For $I=(Z_1,\ldots,Z_k)\in\Gamma^k$,
set $|I|=k$ and $Z^I=Z_1\cdots Z_k$, with $Z^\emptyset$ the identity.
We write $\Omega\phi=(\Omega_{ij}\phi)_{i<j}$ and
$Z^{\leq k}\phi=(Z^I\phi)_{|I|\leq k}$. For a family of fields we sum
the individual fluxes or norms. In particular,
\[
 E[Z^{\leq1}\phi](\Sigma_u)=E[\phi,\Omega\phi](\Sigma_u)+E[T\phi](\Sigma_u).
\]
We will estimate $E[T\phi]$ separately because it decays faster.
Throughout, $s_+=1+|s|$ for any real $s$.

\subsection{Main results}

We study the Cauchy problem for \eqref{maineq} on $\mathcal M$ with
initial data $(\phi,T\phi)|_{\widetilde\Sigma_0}=(\phi_0,\phi_1)$.
For smooth, compactly supported data the solution exists globally on
$\mathcal M$ (see \cite[Section~1.3, footnote~1]{Mei-Wei-Yang:SW:Sch}). Our first
result gives decay estimates for the energy fluxes and the solution.

\begin{thm}
\label{thm:pointwise-decay}
Let $\frac{1+\sqrt{17}}{2}<p<5$ and $a=\min\{p-1,3\}$. Consider the solution of
\eqref{maineq} with smooth, compactly supported initial data
$(\phi_0,\phi_1)$ of arbitrary size.
\begin{itemize}
\item [(1)]
For $u\geq u_0$, the energy fluxes satisfy
\begin{equation}\label{mainE}
 E[\phi,\Omega\phi](\Sigma_u)\leq Cu_+^{1-2a},\qquad
 E[T\phi](\Sigma_u)\leq Cu_+^{-1-2a}.
\end{equation}
\item [(2)]
The following pointwise bounds hold throughout $\mathcal M$.
\begin{equation}\label{mainPt}
 |\phi|\leq
 \begin{cases}
 C(1+\tv)^{-a},& r_0\leq r\leq 5M,\\[4pt]
 Cv_+^{-1}u_+^{1-a},& r>5M.
 \end{cases}
\end{equation}
\end{itemize}
Here $C$ depends on $p$, $M$, the initial data and the choice
of foliation.
\end{thm}

The pointwise estimates in \eqref{mainPt} are sharp. For each $p$
a single solution attains both rates.

\begin{thm}\label{thm:sharp}
Let $\frac{1+\sqrt{17}}{2}<p<5$ and $a=\min\{p-1,3\}$. There are
smooth, compactly supported, spherically symmetric initial data of
arbitrarily small size for which the solution of \eqref{maineq} satisfies
\[
 |\phi|\simeq
 \begin{cases}
 (1+\tv)^{-a},&r_0\leq r\leq 5M,\quad \tv\ \text{large},\\[3pt]
 v_+^{-1}u_+^{1-a},&r>5M,\quad u\ \text{large}.
 \end{cases}
\]
The constants in each estimate are uniform in $r$ in the indicated
region.
\end{thm}

\begin{Remark}
For fixed $r>5M$ we have $u_+\simeq v_+\simeq 1+\tv$. Thus the
optimal decay exponent at every fixed $r>2M$ is the same as on
the event horizon. For $4\leq p<5$ this gives the rate in Price's
law, including the endpoint $p=4$ without a logarithmic loss.
\end{Remark}

\begin{Remark}
We assume compact support so that the solution vanishes on
$\mathcal H_{u_0}$. For more general data one would first need
weighted estimates in the exterior of a forward light cone, where the
metric is close to the Minkowski metric.
\end{Remark}

\subsection{Outline of the proofs}

The key step in the proof of Theorem~\ref{thm:pointwise-decay} is
to improve the decay of $E[\phi,\Omega\phi](\Sigma_u)$ from
$u^{-2+\epsilon}$ in \cite[Proposition~5.1]{Mei-Wei-Yang:SW:Sch} to $u^{3-2p}$
for $p<4$ and $u^{-5}$ for $p\geq4$. We use the same basic estimates
as in that work. For bounded $r$ we use the integrated local energy
estimate, also called the Morawetz estimate. For the flat-space
prototype, see Morawetz \cite{Morawetz68:KG}. For its use on Schwarzschild
spacetimes, see \cite{Alinhac:multiplier2009,Blue20:linGra:Schwarz,Blue03:ILD:Schwarz,Blue05:spin2:Schwarz,Blue07:Mor:NLW:Sch,Blue06:semiNLW:Schwarz,Dafermos-note,dafermos-redshift}.
Blue and Soffer \cite{BlueSofferErrata} corrected the commutator argument
in \cite{Blue03:ILD:Schwarz,Blue05:spin2:Schwarz}. The corrected argument
recovers the linear result of \cite{Blue05:spin2:Schwarz} and the defocusing
cubic estimate of \cite{Blue03:ILD:Schwarz} for radial data.
Near the photon sphere $r=3M$, trapping causes the estimate to
degenerate \cite{Blue13:decay:trap,Jan15:GauB,Mihai12:Strichartz:Kerr}.
Here we combine the local energy estimate with logarithmic loss and
the Strichartz estimates of \cite[Theorems~1.3 and~1.4]{Tataru10:Strich:Schwarz}. For
related estimates see \cite{Mihai20:ILE:Kerr:p,Tataru20:ILE:nontrap,Tataru12:Strichartz:par,Tataru15:ILE:Maxwell:Schwarz,Mihai11:ILE:Kerr}.
For large $r$ we use the $r$-weighted energy estimates of Dafermos
and Rodnianski \cite[Section~4]{newapp}, as in
\cite{Dafermos22:qusilinear,Masy21:Price:spins,Georgios16:rp}.

In this outline we write $r^\gamma L$ for the multiplier
$f(u)r^\gamma L$, where $f$ is decreasing and $f\simeq1$.
It gives a flux with weight
$r^\gamma$ and a spacetime integral with weight $r^{\gamma-1}$.
Averaging the latter over $[U,2U]$ gives a factor $U^{-1}$.
The coefficient of the angular term is $2-\gamma$ to leading
order, so we use $0<\gamma<2$. To improve the decay, we need
higher powers of $r$ in the spacetime integral.

Inspired by the work of Angelopoulos, Aretakis and Gajic
\cite{stefanos18:vector}, we commute the equation for $r\phi$ with
$\frac{r^2}{D}L$ to gain two powers of $r$ in the spacetime integral.
The function $\Phi_1=\frac rD L(r\phi)$ satisfies
\[
 \Box_g\Phi_1=\frac{1}{rD}L\big((2-3\mu)\Phi_1\big)
 -\frac{\mu}{r}\phi+p|\phi|^{p-1}\Phi_1+(3-p)r|\phi|^{p-1}\phi.
\]
In the weighted energy identity the first term on the right gives
a positive square and a mixed term through the product
$L(r\Phi_1)L\Phi_1=r|L\Phi_1|^2+D\Phi_1 L\Phi_1$.
Let $\Proj_\ell$ denote the orthogonal projection onto the spherical
harmonics of degree $\ell$, and let $\Proj_{\geq j}$ and $\Proj_{\leq j}$
denote the sums over $\ell\geq j$ and $\ell\leq j$, respectively.
In particular,
$\Proj_0\phi=(4\pi)^{-1}\int_{S^2}\phi\,\dd\omega$ and
$\Proj_{\geq1}\phi=\phi-\Proj_0\phi$.
For $\Proj_{\geq1}\Phi_1$ we control the mixed term by completing
the square and using the Poincar\'e inequality on $S^2$. This leaves
an error involving $\Proj_0\Phi_1$. For $u_0\leq u_1<u_2$,
$0<\gamma<\min\{2,2p-5\}$ and small $\epsilon>0$, we obtain
\begin{equation}\label{outline:phi1}
\begin{aligned}
 &\int_{\mathcal H_{u_2}} r^\gamma |L(r\Phi_1)|^2\,\dd r\,\dd\omega
 +\int_{u_1}^{u_2}\!\int_{\mathcal H_u} r^{\gamma-1}
   \big(|L(r\Phi_1)|^2+|\Phi_1|^2+|\anggrad\Phi_1|^2\big)
   \,\dd r\,\dd\omega\,\dd u\\
 &\quad\lesssim \int_{\mathcal H_{u_1}}r^\gamma |L(r\Phi_1)|^2\,\dd r\,\dd\omega
 + E[Z^{\leq1}\phi](\Sigma_{u_1})\\
 &\qquad+\int_{u_1}^{u_2}\!\int_{\mathcal H_u}
 \Big[r^{\gamma-1}\big(|\Proj_0\Phi_1|^2+|\phi|^2\big)
       +u_+^{1+\epsilon}r^{\gamma+4}|\phi|^{2p}\Big]
       \,\dd r\,\dd\omega\,\dd u .
\end{aligned}
\end{equation}
To estimate $\Proj_0\Phi_1$, we integrate \eqref{maineq} over $S^2$.
The integral of $\Delta_{S^2}\phi$ vanishes, so
\[
 \partial_u\left(\frac{D}{r}\Proj_0\Phi_1\right)
 =-\frac{2MD}{r^2}\Proj_0\phi
  -rD\Proj_0(|\phi|^{p-1}\phi).
\]
We integrate in $u$ at fixed $v$ from $\mathcal H_{u_0}$, where
$\Phi_1=0$. Using the pointwise bound
$|\phi|\lesssim(rv)^{-1/2}u_+^{-1/2+\epsilon}$ from
\cite[Theorem~1]{Mei-Wei-Yang:SW:Sch}, we obtain
\begin{equation}\label{outline:p0}
 |L(r\Proj_0\phi)|=\frac D r|\Proj_0\Phi_1|
 \lesssim r^{-3/2}v^{-3/2}u_+^{1/2+\epsilon}+v^{1-p}.
\end{equation}
For $r\simeq u\simeq v$ the two terms are of order $u^{-5/2+\epsilon}$
and $u^{1-p}$. Since $\epsilon>0$ can be taken arbitrarily small,
the threshold is $p=7/2$, where $1-p=-5/2$. We therefore treat
the cases $p<7/2$ and $p\geq7/2$ separately.

\smallskip
\noindent\emph{The case $(1+\sqrt{17})/2<p<7/2$.}
For large $u$ and $r\geq u$, we have $r\simeq v$. Taking
$\epsilon<7/2-p$ in \eqref{outline:p0} gives
$|L(r\Proj_0\phi)|\lesssim v^{1-p}$. Thus
\[
 \int_u^\infty |L(r\Proj_0\phi)|^2\,\dd r
 \lesssim\int_u^\infty (u+r)^{2-2p}\,\dd r\lesssim u^{3-2p}.
\]
This suggests energy decay $u^{3-2p}$ and, by the trace estimates,
the pointwise bound $|\phi|\lesssim v^{-1}u^{2-p}$ for $r\geq u$.

To choose the weight for $\Phi_1$, we first estimate the contribution
of $\Proj_0\Phi_1$ to \eqref{outline:phi1}. For
$0<\gamma<\min\{1,2p-5\}$, \eqref{outline:p0} gives
\[
 \int_{\mathcal H_u} r^{\gamma-1}|\Proj_0\Phi_1|^2\,\dd r\,\dd\omega
 \lesssim u^{\gamma+4-2p}+u^{-2+2\epsilon}.
\]
On the left of \eqref{outline:phi1}, the terms in $\Phi_1$ and
$\anggrad\Phi_1$ give the weight $r^q$, $q=\gamma+1$, on
$|L(r\phi)|^2$ and the corresponding terms for the rotations.
By Lemma~\ref{decaymethod}, to obtain energy decay $u^{-d}$ with
$d=2p-3$, it suffices to bound the integral of this flux over
$[U,2U]$ by $CU^{q+1-d}$. The first term above contributes
$O(U^{\gamma+5-2p})=O(U^{q+1-d})$. We choose $q=d/2$ so that both
$q$ and $q-1$ lie in the range $(0,2)$ for $\phi$ and $q-1<2p-5$
as required in \eqref{outline:phi1}. Thus
\[
 \gamma=p-\tfrac52,\qquad
 0<\gamma<2p-5=2\gamma<\gamma+1<2.
\]
Then $q+1-d=-\gamma$, and the second term also contributes at most
$CU^{-\gamma}$ if $2\epsilon<1-\gamma$.

It remains to bound the initial flux of $\Phi_1$ in
\eqref{outline:phi1} by $CU^{-\gamma}$ after averaging over
$U\leq u_1\leq2U$. This requires a spacetime bound for
$r^\gamma|L(r\Phi_1)|^2$. Since the spacetime integral loses one
power of $r$, we would like to use $r^{\gamma+1}L$ for $\Phi_1$.
However, $\gamma+1>2p-5$. Except at $p=3$, where
$(3-p)r|\phi|^{p-1}\phi$ vanishes, the previous pointwise
estimate gives only
\[
 u_+^{1+\epsilon}r^{\gamma+5}|\phi|^{2p}
 \lesssim u_+^{1-p+(2p+1)\epsilon}r^{\gamma+5-2p}
 =u_+^{1-p+(2p+1)\epsilon}r^{-\gamma},
\]
and $\int_R^\infty r^{-\gamma}\,\dd r$ diverges for $0<\gamma<1$.

To handle the whole range $p<7/2$, we split each outgoing cone at
$v=V=4U$. We use $r^{\gamma+1}L$ for $v\leq V$ and $r^\gamma L$
for $v>V$. The two estimates are
\begin{align}
 \int_{u_0}^{2U}\!\int_{\mathcal H_u\cap\{v\leq V\}}
 r^\gamma |L(r\Phi_1)|^2\,\dd r\,\dd\omega\,\dd u
 &\lesssim V^{1-\gamma},\label{outline:inside}\\*
 \sup_{u_0\leq u\leq 2U}
 \int_{\mathcal H_u\cap\{v>V\}}r^\gamma |L(r\Phi_1)|^2\,\dd r\,\dd\omega
 &\lesssim V^{-\gamma}.\label{outline:outside}
\end{align}
Combining \eqref{outline:inside} and \eqref{outline:outside} gives
\begin{equation}\label{outline:average}
 \frac1U\int_U^{2U}\!\int_{\mathcal H_u}
 r^\gamma |L(r\Phi_1)|^2\,\dd r\,\dd\omega\,\dd u
 \lesssim \frac{V^{1-\gamma}}{U}+V^{-\gamma}\lesssim U^{-\gamma}.
\end{equation}
We now set $u_2=4U$ in \eqref{outline:phi1} and average over
$U\leq u_1\leq2U$. By \eqref{outline:average} and the estimates for
$\Proj_0\Phi_1$ and $\phi$, we obtain
\[
 \int_{2U}^{4U}\!\int_{\mathcal H_u} r^q
 \big(|L(r\phi)|^2+|L(r\Omega\phi)|^2\big)\,\dd r\,\dd\omega\,\dd u
 \lesssim U^{-\gamma}.
\]
Lemma~\ref{decaymethod} with $q=p-\tfrac32$ and $d=2q$ gives
$E[\phi,\Omega\phi](\Sigma_u)\lesssim u^{3-2p}$.

\smallskip
\noindent\emph{The case $7/2\leq p<5$.}
We first use \eqref{outline:phi1} with $\gamma=2-\kappa$ and then
with $\gamma=1-\kappa$. After averaging in $u$, we apply the trace
estimates to obtain $|\phi|\lesssim(rv)^{-1/2}u_+^{-3/2+\epsilon}$
for $\kappa$ sufficiently small. Substitution in the equation for
$\Proj_0\Phi_1$ gives, for large $u$ and $r\geq u$,
\[
 |L(r\Proj_0\phi)|\lesssim v^{-3}+v^{1-p}.
\]
The two powers agree at $p=4$. As above, we expect energy decay
$u^{3-2p}$ for $p<4$ and $u^{-5}$ for $p\geq4$. The preceding
argument would require $r^{d/2}L$ for $\Phi_1$, where $d=\min\{2p-3,5\}$.
Since $d/2\geq2$, the angular term loses its positive sign. We therefore
commute once more with $\frac{r^2}{D}L$ and set
$\Phi_2=\frac rD L(r\Phi_1)$.

To control $\Phi_2 L(r\Phi_2)$ we need the Poincar\'e inequality
$\|\anggrad w\|_{L^2(S^2)}^2\geq6\|w\|_{L^2(S^2)}^2$ for \(w=\Proj_{\geq2}\Phi_2\).
Since the first three
distinct eigenvalues of $-\Delta_{S^2}$ are $0,2,6$, we apply the multiplier
$r^\gamma L$ to $\Proj_{\geq2}\Phi_2$ and integrate the equations
for $\Proj_0\Phi_2$ and $\Proj_1\Phi_2$ in $u$ at fixed $v$.
Using the improved decay of $\phi$ and the bounds for $\Phi_1$ to
estimate the nonlinear terms containing $\Phi_1$ or $\Phi_2$, we
obtain for the two choices of $\gamma$ below
\[
 \iint r^{\gamma-1}|\Proj_{\geq2}\Phi_2|^2
 \lesssim 1+\iint r^{\gamma-1}|\Phi_1|^2
 +\iint (4-p)^2u_+^{1+\epsilon}r^{\gamma+6}|\phi|^{2p}.
\]
Here we integrate with respect to $\dd r\,\dd\omega\,\dd u$ over
$u_0\leq u\leq V/2$, $r\geq R$, $v\leq V$. The two integrals on the
right come from $-16M\Phi_1/r^2$ and $(3-p)(4-p)r^2|\phi|^{p-1}\phi$,
respectively.

To estimate $r^2|L(r\Phi_1)|^2=D^2|\Phi_2|^2$ we would like to take
$\gamma=1$. For this weight, the pointwise bound for $\phi$ gives
an integrable power of $u_+$ in the last term and leaves the radial integral
$\int_R^\infty r^{7-2p}\,\dd r$. This integral converges for $p>4$
and diverges for $p\leq4$. At $p=4$ the factor $(4-p)^2$ vanishes.

For $7/2\leq p<4$ we take $\gamma=p-3$ and truncate at $V=4U$.
Since $\gamma+1=p-2<2$, the earlier estimates for $\phi$ bound
the integral involving $\Phi_1$. The last integral is bounded by
$C\int_R^{CV}r^{3-p}\,\dd r\lesssim V^{4-p}$. The same bound holds
for $\iint r^{p-4}|\Proj_{\leq1}\Phi_2|^2$. Hence
$\iint r^{p-2}|L(r\Phi_1)|^2\lesssim V^{4-p}$.
Using $r^{p-2}L$ for $\Phi_1$ and averaging in $u$ gives
$\iint r^{p-3}|L(r\Phi_1)|^2\lesssim V^{3-p}$ on $U\leq u\leq2U$,
$v\leq V$. For $v>V$ we apply the first bound with $V$ replaced by
$2W$ on each region $W<v\leq2W$, $W=2^kV$. Since $r\simeq W$ there
for $u\leq2U$, lowering the weight by one power of $r$ gives
$\sum_{k\geq0}(2^kV)^{3-p}\lesssim V^{3-p}$.

For $4\leq p<5$ we take $\gamma=1$. To control $\iint|\Phi_1|^2$,
we now need the weight $r^2$ on $|L(r\phi)|^2$. We obtain this
bound by using $rL$ for $\Phi_1$ in \eqref{outline:phi1}.
Letting $V\to\infty$ in the $rL$ estimate for $\Proj_{\geq2}\Phi_2$
and using the transport equations for $\Proj_0\Phi_2$ and
$\Proj_1\Phi_2$, we obtain
\[
 \int_{u_0}^\infty\!\int_{\mathcal H_u}
 |\Proj_{\geq2}\Phi_2|^2\,\dd r\,\dd\omega\,\dd u\lesssim1,
 \qquad
 \int_{\mathcal H_u}\big(|\Proj_0\Phi_2|^2+|\Proj_1\Phi_2|^2\big)
 \,\dd r\,\dd\omega\lesssim u^{-1}.
\]
The second bound holds for $u\geq2$. To avoid a logarithmic loss,
we integrate it only over $[U,2U]$. Since $\int_U^{2U}u^{-1}\,\dd u=\log 2$, we obtain
\[
 \int_U^{2U}\!\int_{\mathcal H_u} r^2|L(r\Phi_1)|^2
 \,\dd r\,\dd\omega\,\dd u\lesssim1.
\]
To avoid using the endpoint $\gamma=2$ in \eqref{outline:phi1},
we take $\gamma=3/2$ and average over $U\leq u_1\leq2U$.
We interpolate the averaged initial flux between the weights $r^{1/2}$
and $r^2$. Iteration gives
\[
 \int_U^{2U}\!\int_{\mathcal H_u} r^{1/2}|L(r\Phi_1)|^2
 \,\dd r\,\dd\omega\,\dd u\lesssim U^{-3/2}.
\]

Taking $q=p-2$ for $7/2\leq p<4$ and $q=3/2$ for $4\leq p<5$,
we have proved in both cases that
\[
 \int_U^{2U}\!\int_{\mathcal H_u} r^{q-1}|L(r\Phi_1)|^2
 \,\dd r\,\dd\omega\,\dd u\lesssim U^{q+2-d}.
\]
Since $1<q<2$, we can use \eqref{outline:phi1} with $\gamma=q-1$
and average as before to obtain $E[\phi,\Omega\phi](\Sigma_u)\lesssim u^{-d}$.

\smallskip
\noindent\emph{From energy decay to pointwise decay.}
Let $a=\min\{p-1,3\}$. The energy decay $u^{1-2a}$ and the weighted
flux estimates for $\phi$ and its rotations give, by the trace
estimates, $|\phi|\lesssim v^{-1}u^{1-a}$ for large $u$ and $r\geq u$.
For bounded $r$ they give only $u^{1/2-a}$. We recover the missing
half power using the faster decay of $T\phi$. In the expression for
$L(rT\phi)$ obtained from $2T=L+\Lb$ and the wave equation,
the coefficient of $L(r\Phi_1)$ is $D/(2r^2)$. We can therefore
lower the weight for $\Phi_1$ twice more to obtain
$E[T\phi](\Sigma_u)\lesssim u^{-1-2a}$.

On the spacelike slices $\mathcal S_\tau$ of Section~\ref{sec:interior},
$u=\tau+O(1)$ for $r\geq R$. In particular, $|\phi|\lesssim\tau^{-a}$
at $r=\tau$. The bound for $T\phi$ gives an elliptic estimate for the
spatial derivatives of $\phi$. We integrate from $r=\tau$ and apply
Sobolev embedding on annuli to extend this decay to $2.2M\leq r\leq\tau$.
Near the event horizon we localize to $r\leq2.4M$ and use the local
energy estimate away from the photon sphere. This proves
\eqref{mainPt} up to and across the horizon.

\smallskip
\noindent\emph{Sharpness of the pointwise estimates.}
In Section~\ref{sec:sharpness} we first determine the leading term
of a spherically symmetric solution. Integrating the radial equation
at fixed $v$ and then at fixed $u$ gives the leading term for
$r\geq\sqrt u$. On $\mathcal S_\tau$ we integrate the radial equation
from $r=2M$ to bound the radial derivative. We then integrate from
$r=2\sqrt\tau$ to obtain the leading term at smaller radii. The
same constant $A$, determined by the radiation field
$F(u)=\lim_{v\to\infty}r\phi(u,v)$, occurs in both regions.

To obtain $A>0$, we choose small outgoing data supported far from
the black hole. We compare $F$ with the nonnegative radiation field
of the one-dimensional free wave with the same data for $r\phi$.
For $p\leq4$ the $L^p$ comparison gives $\int |F|^{p-1}F\,\dd u>0$.
For $p\geq4$ the $L^1$ comparison gives $\int F\,\dd u>0$.
At $p=4$ both integrals enter $A$ with the same sign. This proves
Theorem~\ref{thm:sharp}.

\section*{Acknowledgment}
H. Mei is supported by the Guangdong Basic and Applied Basic Research Foundation 2026A1515012128 and the National Natural Science Foundation of China 12501077.

\section{Preliminaries}\label{sec:prelim}
We define the weighted fluxes and recall the energy estimates.
We then show how averaging in $u$ gives decay.

\subsection{Notation and pointwise bounds}
We commute the equation for $r\phi$ with $\frac{r^2}{D}L$ once
or twice, according to the range of $p$.

\begin{definition}
For $r>2M$, define
\begin{equation*}
\Phi_1=\frac{r}{D}L(r\phi),\quad \Phi_2=\frac{r}{D}L(r\Phi_1).
\end{equation*}
\end{definition}

With the projections $\Proj_\ell$ from the introduction, we have
$\Proj_{\leq1}w=\Proj_0w+\Proj_1w$ and $\Proj_{\geq2}w=w-\Proj_{\leq1}w$.
We write $L^q_\omega=L^q(S^2,\dd\omega)$ and use $L^q_{\mathbf x}$
with measure $r^2\,\dd r\,\dd\omega$ on $\widetilde\Sigma_s$.
On $\mathcal H_u$ we have $v\simeq v_+\simeq r+u_+$. When we omit
the measure, $\int_{\mathcal H_u}h$ means
$\int_R^\infty\int_{S^2}h(u,r,\omega)\,\dd\omega\,\dd r$.

\begin{definition}\label{maindefinition}
Let $\mathcal W_1=(\phi,\Omega_{12}\phi,\Omega_{13}\phi,\Omega_{23}\phi)$
and $\mathcal W_2=(T\phi)$. For $j=1,2$ and $\gamma\in\mathbb R$, set
\begin{align*}
 E_j(u)&=\sum_{w\in\mathcal W_j}E[w](\Sigma_u),\qquad E(u)=E_1(u)+E_2(u),\\
 E_{j,\gamma}(u)&=\sum_{w\in\mathcal W_j}\int_{\mathcal H_u}r^\gamma|L(rw)|^2,\\
 E_{1,\gamma}^+(u)&=E_{1,\gamma}(u)+\int_{\mathcal H_u}r^\gamma
 \Big(|\phi|^2+\sum_{w\in\mathcal W_1}|\anggrad w|^2\Big),\\
 E_{2,\gamma}^+(u)&=E_{2,\gamma}(u)+\int_{\mathcal H_u}r^\gamma
 \big(|T\phi|^2+|\anggrad T\phi|^2\big).
\end{align*}
For the estimates of $\Phi_1$ we also set
\[
 E_{3,\gamma}(u)=\int_{\mathcal H_u}r^\gamma|L(r\Phi_1)|^2,\quad
 E_{4,\gamma}(u)=\int_{\mathcal H_u}r^\gamma|\Proj_0\Phi_1|^2,\quad
 E_{5,\gamma}(u)=\int_{\mathcal H_u}r^\gamma|\phi|^{2p}.
\]
\end{definition}

Thus $E_1$ and $E_2$ are the two fluxes in \eqref{mainE}, and
$E_{j,0}^+\lesssim E_j$ for $j=1,2$. For $\gamma>0$ the estimate
for $\Phi_1$ has $E_{3,\gamma}$ on the left and terms involving
$E_{4,\gamma-1}$ and $E_{5,\gamma+4}$ on the right.
Since $R>1$, the weighted integrals increase with $\gamma$.
H\"older's inequality gives interpolation between weights.

The next lemma gives pointwise bounds for $\phi$ in terms of $E_1$ and $E_{1,b}$.

\begin{Lem}\label{lem:flux-pointwise}
Let $d>0$ and $1<b<2$. If $E_1(u)\lesssim u_+^{-d}$ and
$E_{1,b}(u)\lesssim u_+^{b-d}$ for $u\geq u_0$, then on $\Sigma_u$
\begin{equation}\label{transfer}
 |\phi|\lesssim
 \begin{cases}
 u_+^{-d/2},&r_0\leq r\leq R,\\
 (rv_+)^{-1/2}u_+^{(1-d)/2},&r\geq R.
 \end{cases}
\end{equation}
\end{Lem}

\begin{proof}
Set $r_1=\max\{R,u_+\}$. For $r\leq r_1$ it suffices to use $E_1$.
Write $w(u,r,\cdot)$ for the restriction of $w$ to the sphere of
radius $r$ on $\Sigma_u$. By the trace estimate in
\cite[(8)]{Mei-Wei-Yang:SW:Sch},
\begin{equation}\label{trace}
 r\|w(u,r,\cdot)\|_{L^4_\omega}^2\lesssim E[w](\Sigma_u).
\end{equation}
Applying \eqref{trace} to $\phi$ and its rotations and using
$W^{1,4}(S^2)\hookrightarrow L^\infty(S^2)$ gives
$|\phi|\lesssim r^{-1/2}E_1(u)^{1/2}\lesssim r^{-1/2}u_+^{-d/2}$.
This proves \eqref{transfer} up to $r_1$ since $r_0>0$ and
$v_+\simeq u_+$ for $R\leq r\leq r_1$.

For $r\geq r_1$ we use $E_{1,b}$ to estimate $r\phi$.
Choose $2<q<2b$. Since $r^{q/2-b}\leq r_1^{q/2-b}$,
\cite[Lemma~5.2]{Mei-Wei-Yang:SW:Sch} gives, for $w\in\mathcal W_1$,
\begin{equation}\label{wtrace}
 \begin{aligned}
 \|rw(u,r,\cdot)\|_{L^q_\omega}^q
 &\lesssim \|r_1w(u,r_1,\cdot)\|_{L^q_\omega}^q
   +r_1^{q/2-b}E_1(u)^{(q-2)/2}E_{1,b}(u)\\
 &\lesssim r_1^{q/2}E_1(u)^{q/2}
   +r_1^{q/2-b}E_1(u)^{(q-2)/2}E_{1,b}(u)
 \lesssim u_+^{q(1-d)/2}.
 \end{aligned}
\end{equation}
The second inequality follows from \eqref{trace} at $r_1$ since $q<4$.
The last one uses $r_1\simeq u_+$ and the two flux bounds.
Since $q>2$, \eqref{wtrace} and Sobolev embedding on $S^2$ give
$|r\phi|\lesssim u_+^{(1-d)/2}$. As $v_+\simeq r$, this proves \eqref{transfer}.
\end{proof}

For $d=2\min\{p-1,3\}-1$, \eqref{transfer} gives \eqref{mainPt}
directly for $r\geq\max\{R,u_+\}$.

\subsection{The vector field method}
For a scalar field $\psi$ and $k\in\{0,1\}$, define the energy-momentum tensor
\[
 \mathbb T_{\alpha\beta}[\psi,k]
 =\partial_\alpha\psi\,\partial_\beta\psi
 -\tfrac12g_{\alpha\beta}\Big(\partial^\nu\psi\,\partial_\nu\psi
 +\tfrac{2k}{p+1}|\psi|^{p+1}\Big).
\]
Given a vector field $X$, a function $\xi$ and a one-form $m$, define the current
\[
 J_\alpha=\mathbb T_{\alpha\beta}[\psi,k]X^\beta
 +\xi\psi\,\partial_\alpha\psi+\tfrac12(m_\alpha-\partial_\alpha\xi)\psi^2.
\]
With $\pi_X=\tfrac12\mathcal L_X g$, its divergence is
\begin{align*}
 \nabla^\alpha J_\alpha
 &=\Box_g\psi\,(X\psi+\xi\psi)-\frac{k}{p+1}\divg_g(|\psi|^{p+1}X)
 +\mathbb T_{\alpha\beta}[\psi,0]\pi_X^{\alpha\beta}\\
 &\quad+\xi\partial^\alpha\psi\,\partial_\alpha\psi
 +\psi m_\alpha\partial^\alpha\psi
 +\tfrac12(\nabla^\alpha m_\alpha-\Box_g\xi)\psi^2 .
\end{align*}
For a domain $\mathcal D$ with piecewise smooth boundary, Stokes' theorem gives
\begin{equation}\label{eq:energy:id}
 \int_{\partial\mathcal D}\iota_{J^\sharp}\dvol
 =\iint_{\mathcal D}\nabla^\alpha J_\alpha\,\dvol .
\end{equation}
Here $J^\sharp$ is the vector field dual to $J$ under $g$.

To lower the weight by one power of $r$, we need to relate the
$r^\gamma$-weighted flux on the outgoing cones to the spacetime
integral with weight $r^{\gamma-1}$. We use $k=0$ and choose
\[
 X=fr^\gamma L,\qquad \xi=fDr^{\gamma-1},\qquad
 m=\big(cfD\gamma r^{\gamma-2}-f'r^{\gamma-1}\big)L^\flat,
\]
where $f=f(u)$ and $L^\flat=g(L,\cdot)$. Then
$X\psi+\xi\psi=fr^{\gamma-1}L(r\psi)$. We give the identity in
double null coordinates so that the weights on the two null
boundaries are explicit. Recall that
\begin{equation}\label{wave3}
 r^2\Box_g\psi=-\frac{r}{D}\Lb L(r\psi)-\mu\psi+\Delta_{S^2}\psi .
\end{equation}

\begin{Lem}\label{rpw}
Let $\gamma$ and $c$ be constants and let $f=f(u)\in C^1$. 
For any smooth $\psi$ on $\{r>2M\}$, the null components of the
current $J$ defined above are
\begin{equation}\label{Puv}
\begin{split}
 r^2J_v&=fr^\gamma|L(r\psi)|^2-\tfrac12 L\big(fDr^{\gamma+1}\psi^2\big),\\
 r^2J_u&=fDr^\gamma\Big(|\anggrad\psi|^2+
          \big(D\gamma(1-c)+\mu\big)\psi^2\Big)
         +\tfrac12\Lb\big(fDr^{\gamma+1}\psi^2\big),
\end{split}
\end{equation}
where $J_v=J(L)$ and $J_u=J(\Lb)$. After integration over $S^2$, we have
\begin{equation}\label{divs}
 \begin{split}
 &\Lb\int_{S^2}fr^\gamma |L(r\psi)|^2\,\dd\omega\\
 &\quad+L\int_{S^2}fDr^\gamma
 \Big(|\anggrad\psi|^2+\big(D\gamma(1-c)+\mu\big)\psi^2\Big)\,\dd\omega
 +\int_{S^2}\mathcal Q\,\dd\omega=0 ,
 \end{split}
\end{equation}
where
\begin{equation}\label{QQ}
 \begin{split}
 \mathcal Q={}&-f'r^\gamma |L(r\psi)|^2\\
 &+fDr^{\gamma-1}\Big[\gamma |L(r\psi)|^2
     -2D\gamma(1-c)\psi L(r\psi)
     +\big((2-\gamma)D-\mu\big)|\anggrad\psi|^2\\
 &\qquad+\Big\{D\gamma(1-c)\big((2-\gamma)D-2\mu\big)
                  +\mu\big((3-\gamma)D-\mu\big)\Big\}\psi^2\\
 &\qquad+2r^2 L(r\psi)\Box_g\psi\Big] .
 \end{split}
\end{equation}
\end{Lem}

\begin{proof}
Substitution in the current gives \eqref{Puv} since $Lr=-\Lb r=D$.
The last terms cancel in $\Lb(r^2J_v)+L(r^2J_u)$ as $[L,\Lb]=0$.
To obtain \eqref{divs} directly, multiply \eqref{wave3} by
$2fDr^{\gamma-1}L(r\psi)$. The two derivative terms satisfy
\begin{align*}
 2fr^\gamma L(r\psi)\Lb L(r\psi)
 &=\Lb\big(fr^\gamma|L(r\psi)|^2\big)
    +(\gamma fDr^{\gamma-1}-f'r^\gamma)|L(r\psi)|^2,\\
 2\int_{S^2} L(r\psi)\Delta_{S^2}\psi\,\dd\omega
 &=-\int_{S^2}\big(rL|\anggrad\psi|^2+2D|\anggrad\psi|^2\big)\,\dd\omega .
\end{align*}
For a radial function $f_0(r)$, the product rule gives
\[
 L(fDr^\gamma f_0\psi^2)=fDr^{\gamma-1}\Big[
  2f_0\psi L(r\psi)+\big(rLf_0+((\gamma-2)D+\mu)f_0\big)\psi^2\Big].
\]
Taking $f_0=D\gamma(1-c)+\mu$ and using $rLD=-rL\mu=D\mu$ gives
\eqref{divs} with $\mathcal Q$ as in \eqref{QQ}.
\end{proof}

After integration in $u$ and $v$, the first two terms in
\eqref{divs} give the outgoing and incoming null fluxes, respectively.
To estimate the spacetime integral of $\mathcal Q$, we substitute the equation
for $\psi$ into \eqref{QQ}. The two commuted equations contribute
different multiples of $\psi L(r\psi)$, so we choose $c$ separately
in each case to control this mixed term. A decreasing $f$ gives the
additional positive term $-f'r^\gamma|L(r\psi)|^2$, which we use
to absorb nonlinear terms.

\subsection{Energy estimates for the solution}
We first apply the identity to $\phi$ and its first derivatives.
These estimates also control the errors that arise when we commute
the equation.

From now on we assume $\frac{1+\sqrt{17}}2<p<5$.
For any small $\delta>0$, Proposition~5.1 and Theorem~1 of
\cite{Mei-Wei-Yang:SW:Sch} give
\begin{equation}\label{weak}
 E(u)\lesssim_\delta u_+^{-2+\delta},\qquad
 |\phi|\lesssim_\delta
 \begin{cases}
 (1+\tv)^{-1+\delta},&r_0\leq r\leq R,\\
 (rv_+)^{-1/2}u_+^{-1/2+\delta},&r\geq R .
 \end{cases}
\end{equation}
Here we used $u_+\simeq v_+\simeq1+\tv$ for $5M\leq r\leq R$.

\begin{Lem}\label{basic}
For $u_0\leq u_1\leq u_2$, $j=1,2$ and $0<\gamma<2$, we have
\begin{align}
 E_j(u_2)&\lesssim E_j(u_1),\label{quasi}\\
 E_{j,\gamma}(u_2)+\int_{u_1}^{u_2}E_{j,\gamma-1}^+(u)\,\dd u
 &\lesssim_\gamma E_j(u_1)+E_{j,\gamma}(u_1).\label{est2}
\end{align}
Moreover, for $u_2\geq u_1\geq2$ and any $N>0$,
\begin{equation}\label{intE}
 \int_{u_1}^{u_2} E_j(u)\,\dd u \lesssim_N \log^2(2+u_2) E_j(u_1)+E_{j,1}(u_1)+u_1^{-N}.
\end{equation}
For any compact interval $K\subset [r_0,\infty)$ with $3M\notin K$
and $w\in\mathcal W_j$, we have
\begin{equation}\label{localLE}
 \iint_{\mathcal D_{u_1,u_2}\cap\{r\in K\}} \big(|\partial w|^2+|w|^2\big)\,\dvol \lesssim_K E[w](\Sigma_{u_1}),
\end{equation}
where $|\partial w|$ is defined in Section~\ref{def1}.
\end{Lem}

\begin{proof}
Since each $Z\in\Gamma$ is Killing,
$\Box_g w$ equals $|\phi|^{p-1}w$ for $w=\phi$ and
$p|\phi|^{p-1}w$ for $w=Z\phi$.
By \cite[Lemma~3.3]{Mei-Wei-Yang:SW:Sch},
$|\phi|^{p-1}\in L^k_{\tv}L^\ell_{\mathbf x}$ for some $1<k<2$ with $1/k+3/\ell=2$.
H\"older's inequality gives
\[
 \||\phi|^{p-1}w\|_{L^1_{\tv}L^2_{\mathbf x}}
 \leq \||\phi|^{p-1}\|_{L^k_{\tv}L^\ell_{\mathbf x}}\|w\|_{L^q_{\tv}L^m_{\mathbf x}},
 \qquad \frac1q=1-\frac1k,\quad \frac1m=\frac12-\frac1\ell .
\]
The pair $(q,m)$ is admissible since $1/q+3/m=1/2$ and $q>2$.
We split the time axis into finitely many intervals on which the first
factor is small enough to absorb the source in the Strichartz estimate.
As in \cite[Corollary~2.1]{Mei-Wei-Yang:SW:Sch}, this gives
$E[w](\Sigma_{u_2})\lesssim E[w](\Sigma_{u_1})$ for each $w$
and the integrated local energy estimate with logarithmic loss at
$r=3M$. This proves \eqref{quasi} and \eqref{localLE}.
To prove \eqref{est2}, we extend \cite[Proposition~5.2]{Mei-Wei-Yang:SW:Sch}
to $0<\gamma<2$. In Lemma~\ref{rpw} we take
\[
 f(u)=1+\sigma\int_u^\infty z_+^{-1-\sigma}\,\dd z,\qquad \sigma>0.
\]
Then $1\leq f\leq3$ and $-f'=\sigma u_+^{-1-\sigma}$. With $\psi=w$
and $c=\gamma/2$, the quadratic terms in the brackets in \eqref{QQ}
are, up to $O(\mu)(|L(rw)|^2+w^2+|\anggrad w|^2)$,
\[
 \gamma\big(L(rw)-(1-\gamma/2)w\big)^2
 +\gamma(1-\gamma/2)^2w^2+(2-\gamma)|\anggrad w|^2 .
\]
For large $r$ these terms control $|L(rw)|^2+w^2+|\anggrad w|^2$.
We bound the nonlinear term by
\[
 r^{\gamma+1}|L(rw)|\,|\phi|^{p-1}|w|
 \leq \varepsilon u_+^{-1-\sigma}r^\gamma |L(rw)|^2
 +C_\varepsilon u_+^{1+\sigma}r^{\gamma+2}|\phi|^{2(p-1)}|w|^2 .
\]
We absorb the first term using $-f'r^\gamma |L(rw)|^2$. By \eqref{weak},
\[
 u_+^{1+\sigma}r^3|\phi|^{2(p-1)} \lesssim r^{5-2p}u_+^{2-p+\sigma+2(p-1)\delta}.
\]
Since $2p>5$, we choose $\sigma,\delta$ small and then $r$ large
so that we can absorb the second term into $r^{\gamma-1}w^2$.

We multiply \eqref{divs} by a smooth radial cutoff that vanishes for
$r\leq R'$ and equals one for $r\geq2R'$, with $R'>R$ large. We integrate
over $\{u_1\leq u\leq u_2,\ r\geq R,\ v\leq V\}$. Since
$D\gamma(1-\gamma/2)+\mu>0$, the flux through $\Hb_V$ is nonnegative
and can be dropped. We use \eqref{localLE} and \eqref{quasi} to bound
the errors for $R\leq r\leq2R'$. Letting $V\to\infty$ and summing over
$w\in\mathcal W_j$ gives \eqref{est2}.

To prove \eqref{intE}, we use $rLw=L(rw)-Dw$ and \eqref{est2} with
$\gamma=1$ to bound the time integral of the flux through $\mathcal H_u$.
On the spacelike part of $\Sigma_u$, \eqref{localLE} leaves only a
neighborhood of the photon sphere. As in
\cite[Proposition~5.1]{Mei-Wei-Yang:SW:Sch}, we fix a large $N_0$.
For $|r^*|\geq u^{-N_0}$ the local energy estimate with logarithmic loss
gives a bound of $C_{N_0}\log^2(2+u_2)E_j(u_1)$. For $|r^*|<u^{-N_0}$ the
same estimate controls the radial derivative without loss.
For the other terms we use H\"older's inequality and
\cite[Lemma~5.1]{Mei-Wei-Yang:SW:Sch} on $U\leq u\leq2U$.
Taking the $L^4_{\tv}L^{12}_{\mathbf x}$ norm over $\tv\lesssim U$, we get
\[
 \iint_{\mathcal D_{U,2U}\cap\{|r^*|<u^{-N_0}\}}
  (|Tw|^2+|\anggrad w|^2+|w|^2)\,\dvol
 \lesssim U^{-5N_0/6+1/2}\|Z^{\leq2}\phi\|_{L^4_{\tv}L^{12}_{\mathbf x}}^2
 \lesssim U^{-5N_0/6+5/2}.
\]
Choosing $5N_0/6>N+5/2$ and summing over $U=2^ku_1$, $k\geq0$, proves
\eqref{intE}.
\end{proof}

For $7/2\leq p<5$, we also need the higher order energy estimate
\begin{equation}\label{highLE}
 \sup_{u\geq u_0} E[Z^{\leq2}\phi](\Sigma_u)+\sup_{s\geq0} E[Z^{\leq2}\phi](\widetilde\Sigma_s)
 +\sum_{|I|\leq2}\iint_{\mathcal M\cap\{r\in K\}}
 (|\partial Z^I\phi|^2+|Z^I\phi|^2)\,\dvol \lesssim_K 1 ,
\end{equation}
where $K$ is as in Lemma~\ref{basic}. Commuting the equation twice, we have
\[
 \big|\Box_g Z_iZ_j\phi-p|\phi|^{p-1}Z_iZ_j\phi\big| \lesssim |\phi|^{p-2}|Z_i\phi|\,|Z_j\phi|,\qquad Z_i,Z_j\in\Gamma .
\]
By Proposition~3.3 in \cite{Mei-Wei-Yang:SW:Sch} and Sobolev
embedding, $\|Z\phi\|_{L^\infty_{\tv}L^6_{\mathbf x}}\lesssim 1$ for each $Z\in\Gamma$.
To apply the same argument to $Z_iZ_j\phi$, we only need to show
\[
 \int_0^\infty\||\phi|^{p-2}\|_{L^6_{\mathbf x}(\widetilde\Sigma_s)}\,\dd s \lesssim 1 .
\]
Let $m=6(p-2)\geq9$. For large $s$, \eqref{weak} gives
\begin{align*}
 \int_{\widetilde\Sigma_s\cap\{r\leq R\ \text{or}\ R^*\leq r^*\leq s/2\}}
 |\phi|^m r^2\,\dd r\,\dd\omega
 &\lesssim s^{-m(1-\delta)}
       \left(1+\int_R^\infty r^{2-m/2}\,\dd r\right),\\
 \int_{\widetilde\Sigma_s\cap\{r\geq R,\ r^*>s/2\}}
 |\phi|^m r^2\,\dd r\,\dd\omega
 &\lesssim s^{2-m}\int_{u_0}^\infty u_+^{-m(1/2-\delta)}\,\dd u .
\end{align*}
For the second bound we used $\dd r=-2D\,\dd u$ on $\widetilde\Sigma_s$.
By finite speed of propagation, $r\simeq v\simeq s$ on the support
of $\phi$ where $r^*>s/2$. For small $\delta$, the sixth roots of
both bounds are integrable in $s$. Thus
$|\phi|^{p-2}|Z_i\phi|\,|Z_j\phi|\in L^1_{\tv}L^2_{\mathbf x}$ by H\"older's
inequality. Applying Propositions~2.1 and~2.2 of
\cite{Mei-Wei-Yang:SW:Sch} as in the proof of \eqref{quasi} gives \eqref{highLE}.

Thus the local energy estimate controls the errors on bounded
intervals of $r$ away from $3M$. The term still needed for decay
in \eqref{intE} is $E_{j,1}(u_1)$. We next show how to control it
by averaging a flux with a higher weight.

\subsection{Decay lemmas}
We use two forms of averaging. The first gives a bound on a single
slice from an integral over a time interval. The second combines
this argument with interpolation in the weight.
\begin{Lem}\label{decaylemma}
Let $d>0$ and let $f\geq0$ be measurable and  locally bounded on $[2,\infty)$.
Suppose one of the following holds for all large $x$ and all $x\leq y\leq2x$.
\begin{enumerate}
 \item[\textup{(i)}] $\displaystyle f(y)\lesssim f(x)+x^{-d},\qquad
        \int_x^{2x}f(z)\,\dd z\lesssim x^{1-d}.$
 \item[\textup{(ii)}] $\displaystyle f(y)+\int_x^y f(z)\,\dd z
       \leq C f(x)+C\int_x^y z^{-d}\,\dd z$
       for some constant $C\geq1$.
\end{enumerate}
Then $f(u)\lesssim u^{-d}$.
\end{Lem}

\begin{proof}
In \textup{(i)}, averaging over $y/2\leq x\leq y$ gives
$f(y)\lesssim y^{-1}\int_{y/2}^yf(x)\,\dd x+y^{-d}\lesssim y^{-d}$.

In \textup{(ii)}, fix $h>2C^2$. For $x\geq h$ large, average the
estimate on $[z,x+h]$ over $x\leq z\leq x+h$, and use it on $[x,x+h]$ to get
\[
 f(x+h)\leq\frac Ch\int_x^{x+h}f(z)\,\dd z+Chx^{-d}
 \leq\frac{C^2}{h}f(x)+(C^2+Ch)x^{-d}.
\]
For large $x$, $(1+h/x)^d C^2/h\leq3/4$, so iteration bounds $x^df(x)$.
\end{proof}

We now use the integral of $E_{j,q}$ over $[U,2U]$ to estimate $E_j$.

\begin{Lem}\label{decaymethod}
Let $j=1,2$, $1\leq q<2$ and $d>q$. Suppose that for all large $U$,
\begin{equation}\label{moment-input}
 \int_U^{2U}E_{j,q}(u)\,\dd u\lesssim U^{q+1-d}.
\end{equation}
Then
\[
 E_j(u)\lesssim u_+^{-d},\qquad E_{j,b}(u)\lesssim u_+^{b-d}, \qquad 0\leq b\leq q .
\]
\end{Lem}

\begin{proof}
By \eqref{moment-input} choose $x\in[U,2U]$ with
$E_{j,q}(x)\lesssim U^{q-d}$. Splitting at $r=\epsilon U$ and
using \eqref{quasi}, we get for $0<\epsilon<1$
\[
 E_{j,1}(x)\leq \epsilon U E_{j,0}(x)+(\epsilon U)^{1-q}E_{j,q}(x)
 \lesssim \epsilon U E_j(U)+\epsilon^{1-q}U^{1-d}.
\]
By \eqref{quasi} and \eqref{intE} with $N=d$,
\[
 U E_j(4U)\lesssim\int_x^{4U}E_j(u)\,\dd u
 \lesssim\big(\log^2(2+U)+\epsilon U\big)E_j(U)+\epsilon^{1-q}U^{1-d}.
\]
Choose $\epsilon$ small and then $U$ large. Iterating
$(4U)^d E_j(4U)\leq\tfrac12 U^d E_j(U)+C_d$ gives $E_j(U)\lesssim U^{-d}$.
By \eqref{est2} on $[x,2U]$,
$E_{j,q}(2U)\lesssim E_j(x)+E_{j,q}(x)\lesssim U^{q-d}$.
Interpolation with $E_{j,0}\lesssim E_j$ completes the proof.
\end{proof}

Thus to prove $E_j(u)\lesssim u_+^{-d}$ it suffices to prove
\eqref{moment-input} for one $q$ with $1\leq q<2$ and $q<d$.
We obtain this bound by commuting the equation for $r\phi$ with
$\frac{r^2}{D}L$.

\section{Decay of the energy fluxes}\label{sec:energy-decay}
In this section we prove part~\textup{(1)} of
Theorem~\ref{thm:pointwise-decay}. We first derive the estimates
common to both ranges of $p$. We then treat $p<7/2$ and $p\geq7/2$
separately, since the latter range requires a second commutation.

We record the equations for $\Phi_1$ and $\Phi_2$ and the transport
equations for their projections of degrees zero and one.
Write $\src_0=|\phi|^{p-1}\phi$.
\begin{Lem}\label{Equ-of-phi12}
Let $\phi$ solve \eqref{maineq}. Then $\Phi_1$ satisfies
\begin{equation}\label{phi1}
\Box_g\Phi_1=\frac{1}{rD}L\Big((2-3\mu)\Phi_1\Big)+\src_1,
\end{equation}
where
\[
 \src_1=-\frac{\mu}{r}\phi+p|\phi|^{p-1}\Phi_1+(3-p)r\src_0 .
\]
The equation for $\Phi_2$ is
\begin{equation}\label{phi2}
\Box_g\Phi_2=\frac{4}{r-2M}L\Big(\frac{r-3M}{r}\Phi_2\Big)-\frac{2(r-6M)}{r^3}\Phi_2-\frac{16M\Phi_1}{r^2}+\src_2,
\end{equation}
where
\[
 \src_2=p|\phi|^{p-1}\Phi_2+p(p-1)|\phi|^{p-3}\phi\Phi_1^2
 +2p(3-p)r|\phi|^{p-1}\Phi_1+(3-p)(4-p)r^2\src_0 .
\]
We set $|\phi|^{p-3}\phi=0$ at $\phi=0$. The projections of
degrees zero and one satisfy
\begin{align}
 \Lb\Big(\frac{D}{r}\Proj_0\Phi_1\Big)
 &=-\frac{D\mu}{r}\Proj_0\phi-rD\Proj_0\src_0,\label{lbp0phi1}\\
 \Lb\Big(\frac{D}{r}\Proj_1\Phi_1\Big)
 &=-\frac{D(2+\mu)}{r}\Proj_1\phi-rD\Proj_1\src_0,\label{lbp1phi1}\\
 \Lb\Big(\frac{D^2}{r^3}\Proj_0\Phi_2\Big)
 &=\frac{D^2}{r^3}\big((2-7\mu)\Proj_0\Phi_1-r^2\Proj_0\src_1\big),\label{lbp0phi2}\\
 \Lb\Big(\frac{D^2}{r^3}\Proj_1\Phi_2\Big)
 &=-\frac{D^2}{r^3}\big(7\mu\Proj_1\Phi_1+r^2\Proj_1\src_1\big).\label{lbp1phi2}
\end{align}
\end{Lem}
\begin{proof}
The calculation is given in the appendix.
\end{proof}
The identities in Lemma~\ref{Equ-of-phi12} hold in distributions.
On bounded time intervals, the spacelike energy estimates for
$Z^{\leq2}\phi$ in \cite[Proposition~3.3 and Lemma~5.1]{Mei-Wei-Yang:SW:Sch}
and \eqref{maineq} give $\phi\in H^3_{\mathrm{loc}}$ for $r>2M$.
For $p\geq7/2$, the nonlinearity is $C^3$, so one further commutation
by difference quotients along the Killing flows, followed by the same
recovery of radial derivatives, gives $\phi\in H^4_{\mathrm{loc}}$.
Thus we may justify the integrated form of \eqref{divs} by smooth
approximation in $H^2$ on each bounded truncation before passing
to the limit.

We now apply Lemma~\ref{rpw} to \eqref{phi1}. The term
$L((2-3\mu)\Phi_1)$ gives a useful square and a mixed term.
For $\gamma>0$ we use the angular energy to control the mixed
term for $\Proj_{\geq1}\Phi_1$, leaving $\Proj_0\Phi_1$ on the right.
For $\gamma<0$ a different choice of $c$ avoids this error.
\begin{Lem}\label{rp-weight-phi1}
Let $2\leq u_1<u_2$. For $0<\gamma<\min\{2p-5,2\}$ and
$0<\epsilon<p-2$ we have
\begin{equation}\label{e31}
\begin{split}
 &E_{3,\gamma}(u_2)
  +\int_{u_1}^{u_2}\big(E_{3,\gamma-1}+E_{1,\gamma+1}\big)(u)\,\dd u\\
 &\quad\lesssim E(u_1)+E_{3,\gamma}(u_1)+E_{1,\gamma}(u_1)
  +\int_{u_1}^{u_2}\big(E_{4,\gamma-1}(u)+u^{1+\epsilon}
          E_{5,\gamma+4}(u)\big)\,\dd u .
\end{split}
\end{equation}
For $-2<\gamma<\min\{0,2p-6\}$ and $0<\epsilon<1$ we have
\begin{equation}\label{e32}
 E_{3,\gamma}(u_2)
 +\int_{u_1}^{u_2}(E_{3,\gamma-1}+E_{1,\gamma+1})\,\dd u
 \lesssim E(u_1)+E_{3,\gamma}(u_1)+E_{1,\epsilon}(u_1)
 +\int_{u_1}^{u_2}E_{5,\gamma+5}\,\dd u .
\end{equation}
Both estimates hold for $u_0\leq u_1<u_2$ if we replace
$u^{1+\epsilon}$ by $u_+^{1+\epsilon}$ in \eqref{e31}.
\end{Lem}

\begin{proof}
We apply Lemma~\ref{rpw} to $\psi=\Phi_1$ with the same multiplier $X=f(u)r^\gamma L$ as in the proof of
Lemma~\ref{basic}. Using $rL\psi=L(r\psi)-D\psi$, we write \eqref{phi1} as
\begin{equation}\label{phi1-expanded}
 r^2\Box_g\psi =\left(2-\frac{\mu}{D}\right)L(r\psi)
 +(6\mu-2)\psi -2M\phi+p r^2|\phi|^{p-1}\psi+(3-p)r^3\src_0 .
\end{equation}
Substituting \eqref{phi1-expanded} into \eqref{QQ} and using $D=1-\mu$,
we find that the quadratic terms in the square brackets are, up to
$O(\mu)(|L(r\psi)|^2+\psi^2+|\anggrad\psi|^2)$,
\[
 (\gamma+4)|L(r\psi)|^2-2\big(\gamma(1-c)+2\big)\psi L(r\psi)
 +(2-\gamma)\big(|\anggrad\psi|^2+\gamma(1-c)\psi^2\big).
\]
For $0<\gamma<2$ take $c=\gamma$. Since
$\gamma(1-\gamma)+2=(2-\gamma)(1+\gamma)$, the expression above equals
\begin{equation}\label{positive-phi1}
 3|L(r\psi)|^2+(1+\gamma)|L(r\psi)-(2-\gamma)\psi|^2
 +(2-\gamma)(|\anggrad\psi|^2-2\psi^2).
\end{equation}
The two squares control $|L(r\psi)|^2+\psi^2$. By the Poincar\'e
inequality, the integral of the last term over $S^2$ is bounded
below by $-2(2-\gamma)\int_{S^2}|\Proj_0\psi|^2\,\dd\omega$.

For $-2<\gamma<0$, we take $c=1-2/\gamma$. Then $\gamma(1-c)=2$,
and without using the Poincar\'e inequality we obtain the determinant
\begin{equation}\label{positive-phi1-2}
 2(\gamma+4)(2-\gamma)-16=-2\gamma(\gamma+2)>0 .
\end{equation}

Thus for large $r$ the quadratic terms control
$|L(r\psi)|^2+|\anggrad\psi|^2+\psi^2$ after integration over $S^2$,
up to $C_\gamma|\Proj_0\psi|^2$ when $\gamma>0$.
The same argument controls $|\anggrad\psi|^2+\psi^2$ in the flux
through $v=V$, since the coefficient $D\gamma(1-c)+\mu$ of $\psi^2$
is greater than $-2$ for $\gamma>0$ and equals $2-\mu$ for $\gamma<0$.

Take $\sigma=\epsilon$ for $\gamma>0$ and $0<\sigma<p-2$ for $\gamma<0$.
As in Lemma~\ref{basic}, we absorb the term involving
$|\phi|^{p-1}\psi$ using $-f'$ and \eqref{weak}, since
\[
 u_+^{1+\sigma}r^3|\phi|^{2(p-1)}
 \lesssim r^{5-2p}u_+^{2-p+\sigma+2(p-1)\delta'}=o(1)
 \quad(r\to\infty)
\]
for $0<2(p-1)\delta'<p-2-\sigma$. Young's inequality bounds
the contribution of $-2M\phi$ by
$\delta r^{\gamma-1}|L(r\psi)|^2+C_\delta r^{\gamma-1}\phi^2$.
For $\src_0$ we use
\[
 r^{\gamma+2}|L(r\psi)|\,|\src_0|
 \leq\begin{cases}
 \delta u_+^{-1-\sigma} r^\gamma |L(r\psi)|^2+
 C_\delta u_+^{1+\sigma} r^{\gamma+4}|\phi|^{2p},&\gamma>0,\\
 \delta r^{\gamma-1}|L(r\psi)|^2+C_\delta r^{\gamma+5}|\phi|^{2p},&\gamma<0 .
 \end{cases}
\]
Taking $\delta$ small and then $r$ large, we obtain from \eqref{QQ}
for $0<\gamma<2$
\begin{equation}\label{positive-div-phi_1}
\begin{split}
 \int_{S^2}\mathcal Q\,\dd\omega
 &\geq c_{\gamma,\sigma}\int_{S^2}
  \Big[r^{\gamma-1}\big(|L(r\psi)|^2+\psi^2+|\anggrad\psi|^2\big)
       +u_+^{-1-\sigma}r^\gamma |L(r\psi)|^2\Big]\,\dd\omega\\
 &\quad -C_{\gamma,\sigma}\int_{S^2}
  \big[r^{\gamma-1}(\phi^2+|\Proj_0\psi|^2)
             +u_+^{1+\sigma}r^{\gamma+4}|\phi|^{2p}\big]\,\dd\omega .
\end{split}
\end{equation}
For $-2<\gamma<0$, we replace the last integrand by
$r^{\gamma-1}\phi^2+r^{\gamma+5}|\phi|^{2p}$.

We choose $R'>2R$ so that \eqref{positive-div-phi_1} holds for
$r\geq R'/2$. We multiply \eqref{divs} by a smooth function of $r$
equal to zero for $r\leq R'/2$ and one for $r\geq R'$. To estimate
the error terms, we use
\[
 \Lb\Phi_1=-\frac{1-2\mu}{r}\Phi_1+\Delta_{S^2}\phi-\mu\phi-r^2\src_0, \qquad T\Phi_1=\frac rD L(rT\phi),\qquad L=2T-\Lb .
\]
Since $|\src_0|\lesssim|\phi|$, for $R\leq r\leq R'$ we have
\[
 |L(r\psi)|+|\anggrad\psi|+|\psi|\lesssim \sum_{j=1}^2\sum_{w\in\mathcal W_j} \big(|w|+|Lw|+|\anggrad w|\big).
\]
By \eqref{localLE} and \eqref{quasi}, the integrals of
$|L(r\psi)|^2+|\anggrad\psi|^2+\psi^2$ over $R\leq r\leq R'$ in $\mathcal D_{u_1,u_2}$
and on $\mathcal H_{u_2}$ are both bounded by $CE(u_1)$.

We use the superscripts $\leq V$ and $>V$ to restrict $\mathcal H_u$
and the corresponding integrals to $v\leq V$ and $v>V$, respectively.
For $r(u_2,V)\geq R'$, we integrate \eqref{divs} over
$\{u_1\leq u\leq u_2,\ r\geq R,\ v\leq V\}$. Since $\dd r=D\,\dd v$
on $\mathcal H_u$, for $0<\gamma<2$ we obtain
\begin{equation}\label{phi1-trunc}
\begin{split}
 & E_{3,\gamma}^{\leq V}(u_2)
   +\int_{u_1}^{u_2}\int_{\mathcal H_u^{\leq V}}
     r^{\gamma-1}\big(|L(r\psi)|^2+\psi^2+|\anggrad\psi|^2\big)\,\dd r\,\dd\omega\,\dd u\\
 &\quad+\int_{\Hb_V^{u_1,u_2}}r^\gamma\big(\psi^2+|\anggrad\psi|^2\big)\,\dd u\,\dd\omega\\
 &\quad\lesssim E(u_1)+E_{3,\gamma}^{\leq V}(u_1)
  +\int_{\Hb_V^{u_1,u_2}}r^\gamma|\Proj_0\psi|^2\,\dd u\,\dd\omega\\
 &\qquad +\int_{u_1}^{u_2}\int_{\mathcal H_u^{\leq V}}
  \big[r^{\gamma-1}(\phi^2+|\Proj_0\psi|^2)
     +u_+^{1+\sigma}r^{\gamma+4}|\phi|^{2p}\big]
       \,\dd r\,\dd\omega\,\dd u .
\end{split}
\end{equation}
For $-2<\gamma<0$ we omit the terms containing $\Proj_0\psi$
and replace $u_+^{1+\sigma}r^{\gamma+4}$ by $r^{\gamma+5}$.

On a fixed interval $[u_0,u_2]$, \eqref{weak} gives
$|\phi|\lesssim_{u_2}r^{-1}$. Thus the radial powers in the
nonlinear error are $\gamma+4-2p$ for $\gamma>0$ and $\gamma+5-2p$
for $\gamma<0$, both below $-1$ in the stated ranges.
Since $r\simeq V$ on $\Hb_V^{u_0,u_2}$ for large $V$, integrating
\eqref{lbp0phi1} from the zero data on $\mathcal H_{u_0}$ gives
\[
 |\Proj_0\Phi_1|\lesssim_{u_2}V(V^{-3}+V^{1-p}).
\]
Hence for $0<\gamma<\min\{2,2p-5\}$ the boundary error tends to
zero and the spacetime error from $\Proj_0\Phi_1$ is finite.

In \eqref{phi1-trunc} we bound the integral of $r^{\gamma-1}\phi^2$
by \eqref{est2} with weight $r^\gamma$ if $\gamma>0$ and
$r^\epsilon$ if $\gamma<0$. Moreover,
$\Omega_{ij}\Phi_1=(r/D)L(r\Omega_{ij}\phi)$ gives
\[
 \int_{\mathcal H_u}r^{\gamma-1}\big(\psi^2+|\anggrad\psi|^2\big)\,\dd r\,\dd\omega
 \simeq E_{1,\gamma+1}(u).
\]
Letting $V\to\infty$ first with $u_1=u_0$ proves finiteness of
$E_{3,\gamma}$ on each cone. For general $u_1$ the same limit gives
\eqref{e31} and \eqref{e32}.
\end{proof}

Two terms on the right of \eqref{e31} remain to be estimated.
The pointwise bound for $\phi$ controls the nonlinear term
$E_{5,\gamma+4}$. To control $E_{4,\gamma-1}$ we use the transport
equation \eqref{lbp0phi1} for $\Proj_0\Phi_1$.

\begin{Lem}\label{firstofp0phi1}
For any $\epsilon>0$ and $r\geq 4M$, we have
\[
 |\Proj_0\Phi_1| \lesssim r\big(v_+^{1-p} +v_+^{-3/2}r^{-3/2}u_+^{1/2+\epsilon}\big).
\]
Here $u,v$ are the null coordinates. For $u\geq 1$, we have
\[
 E_{4,\gamma}(u)\lesssim
 \begin{cases}
 u^{\gamma+5-2p},&p<7/2,\quad 2p-7<\gamma<2p-5,\\
 u^{\gamma-2+\epsilon},&p\geq7/2,\quad 0<\gamma<2,\\
 u^{-2+\epsilon},&p\geq7/2,\quad -2<\gamma\leq0 .
 \end{cases}
\]
Moreover, for all $\frac{1+\sqrt{17}}2<p<5$,
\[
 E_{5,\gamma}(u)\lesssim u^{\gamma+1-3p+\epsilon}, \qquad p-1<\gamma<2p-1,\qquad u\geq1 .
\]
Both estimates hold for $u\geq u_0$ with $u_+$ in place of $u$.
\end{Lem}

\begin{proof}
It suffices to consider $u\geq u_0$ and large $v$ by finite speed
of propagation and local regularity. Put $\rho=r(u',v)$ and take
$\delta>0$ small with $p\delta<\min\{1,p/2-1\}$.
By \eqref{weak},
$\|\phi(u',v,\cdot)\|_{L^\infty_\omega}\lesssim(\rho v)^{-1/2}(u')_+^{-1/2+\delta}$
also for $4M\leq\rho\leq R$, since then $u'\simeq v\simeq\tv$.
Integrating \eqref{lbp0phi1} at fixed $v$ from the zero data gives
\[
 \frac{|\Proj_0\Phi_1|}{r}
 \lesssim\int_{u_0}^u\big(\rho^{-2}\|\phi\|_{L^\infty_\omega}+
                  \rho\|\phi\|_{L^\infty_\omega}^p\big)(u',v)\,\dd u' .
\]
For $u'\leq v/2$, $\rho\simeq v$, so this part is bounded by
\[
 C\int_{u_0}^u(v^{-3}(u')_+^{-1/2+\delta}
      +v^{1-p}(u')_+^{-p/2+p\delta})\,\dd u'
 \lesssim v^{-3}u_+^{1/2+\delta}+v^{1-p}.
\]
For $v/2\leq u'\leq u$ we have $u'\simeq u\simeq v$ and
$\dd\rho=-D(\rho)\,\dd u'$. Since $\rho^{1-p/2}\lesssim\rho^{-p\delta}$,
this part is bounded by
\[
 C\int_r^{Cv}\big(v^{-1+\delta}\rho^{-5/2}
       +v^{-p+p\delta}\rho^{-p\delta}\big)\,\dd\rho
 \lesssim v^{-1+\delta}r^{-3/2}+v^{1-p}.
\]
Combining these bounds with $r\lesssim v$ proves the first estimate.

On $\mathcal H_u$, $v\simeq u_++r$. Substituting $r=u_+x$ in the
first integral below and splitting the second at $r=u_+$ gives
\begin{align*}
 E_{4,\gamma}(u)
 &\lesssim \int_R^\infty r^{\gamma+2}(u_++r)^{2-2p}\,\dd r
  +u_+^{1+2\delta}\int_R^\infty r^{\gamma-1}(u_++r)^{-3}\,\dd r\\
 &\lesssim u_+^{\gamma+5-2p}
  +u_+^{-2+2\delta}\begin{cases}
      u_+^\gamma,&\gamma>0,\\
      \log(2+u_+),&\gamma=0,\\
      1,&\gamma<0.
    \end{cases}
\end{align*}
Here $-3<\gamma<\min\{2,2p-5\}$. For $p<7/2$, the first term
dominates for small $\delta$ since
$\gamma+5-2p>\max\{\gamma,0\}-2$. For $p\geq7/2$ take $2\delta<\epsilon$.

Finally \eqref{weak} and the same substitution give
\[
 E_{5,\gamma}(u)\lesssim u_+^{\gamma+1-3p+2p\delta}
 \int_0^\infty x^{\gamma-p}(1+x)^{-p}\,\dd x.
\]
The integral is finite for $p-1<\gamma<2p-1$, so we take $2p\delta\leq\epsilon$.
\end{proof}

The two contributions to $E_{4,\gamma}$ have different powers
of $u$. For $p<7/2$ the nonlinear term gives the slower decay.
For $p\geq7/2$ the other term limits the estimate. We first treat
the range in which one commutation suffices.

\subsection{The case $(1+\sqrt{17})/2<p<7/2$}\label{sec:smaller-p}

In this range the estimates for $\Phi_1$ suffice to improve the
decay of $E_1$ and $E_2$ in \eqref{weak}.

\begin{Prop}\label{final-smallp}
For $\frac{1+\sqrt{17}}{2}<p<\frac{7}{2}$, we have
\[
 E_1(u)\lesssim u_+^{3-2p},\qquad E_2(u)\lesssim u_+^{1-2p}.
\]
Moreover, $|\phi|\lesssim (rv)^{-1/2}u_+^{2-p}$ for $r\geq R$.
\end{Prop}

To improve the decay of $E_1$, we use Lemma~\ref{decaymethod} with
the weight $r^{p-3/2}$. By \eqref{e31}, we first need to estimate
$E_{3,\gamma}$ with $\gamma=p-\frac52$. We do this by averaging
in $u$. To bound the integral of $E_{3,\gamma}$, we would like to
use the weight $r^{\gamma+1}$ for $\Phi_1$. For $p\ne3$ the term
$(3-p)r\src_0$ then requires a bound for $E_{5,\gamma+5}$, but
\eqref{weak} gives the divergent integral
$\int_R^\infty r^{\gamma+5-2p}\,\dd r$.
At $p=3$ this term vanishes. The following argument covers both cases.

We divide $\mathcal H_u$ at $v=V$ and write
\[
 E_{3,\gamma}(u)=E_{3,\gamma}^{\leq V}(u)+E_{3,\gamma}^{>V}(u),
 \qquad
 E_{3,\gamma}^{\leq V}(u)=\int_{\mathcal H_u^{\leq V}}r^\gamma
 |L(r\Phi_1)|^2\,\dd r\,\dd\omega .
\]
We use the higher weight $r^{\gamma+1}$ only for $v\leq V$.
For $v>V$ the weight $r^\gamma$ makes the radial integral finite.

\begin{Lem}\label{egama11}
Let $0<\gamma<2p-5<\gamma+1<2$. For all sufficiently large $V$,
\[
 \int_{u_0}^{V/2}E_{3,\gamma}(u)\,\dd u\lesssim V^{\gamma+6-2p}.
\]
\end{Lem}
\begin{proof}
Put $\beta=\gamma+5-2p\in(-1,0)$ and fix $u_0<u_2\leq V/2$.
Then $r\simeq v$ for $u_0\leq u\leq u_2$ and $v\geq V$.
Choose $\sigma,\delta,\epsilon>0$ so that
$\sigma+2p\delta<\epsilon<\min\{p-2,7-2p\}$.

On $v\leq V$ we use \eqref{phi1-trunc} with weight $r^{\gamma+1}$.
The initial flux vanishes and \eqref{est2} bounds the integral of
$r^\gamma|\phi|^2$ by a constant. Thus
\begin{equation}\label{leqv}
\begin{aligned}
 &\int_{u_0}^{u_2}E_{3,\gamma}^{\leq V}(u)\,\dd u
 +\int_{\Hb_V^{u_0,u_2}}r^{\gamma+1}
 \big(|\anggrad\Phi_1|^2+\Phi_1^2\big)\,\dd u\,\dd\omega\\
 &\quad\lesssim 1+\int_{u_0}^{u_2}\big(E_{4,\gamma}
 +u_+^{1+\sigma}E_{5,\gamma+5}^{\leq V}\big)\,\dd u
 +\int_{\Hb_V^{u_0,u_2}}r^{\gamma+1}|\Proj_0\Phi_1|^2\,\dd u\,\dd\omega .
\end{aligned}
\end{equation}
By Lemma~\ref{firstofp0phi1}, $E_{4,\gamma}\lesssim u_+^\beta$.
Also, \eqref{weak} and $r\lesssim v$ give
\[
 u_+^{1+\sigma}E_{5,\gamma+5}^{\leq V}
 \lesssim u_+^{1-p+\epsilon}\int_0^V v^\beta\,\dd v
 \lesssim u_+^{1-p+\epsilon}V^{1+\beta}.
\]
Both terms contribute $O(V^{1+\beta})$ after integration in $u$.
For $v\geq V$, Lemma~\ref{firstofp0phi1} gives
$|\Proj_0\Phi_1|^2\lesssim v^{4-2p}+v^{-4}u_+^{1+\epsilon}$.
Hence
\begin{equation}\label{conclu1}
 \int_{\Hb_V^{u_0,u_2}}r^{\gamma+1}|\Proj_0\Phi_1|^2\,\dd u\,\dd\omega
 \lesssim V^{1+\beta}+V^{\gamma-1+\epsilon}\lesssim V^{1+\beta}.
\end{equation}

On $V\leq v\leq W$ we use $r^\gamma L$. Since $0<\gamma<1$,
the flux at $v=W$ is nonnegative. At $v=V$, lowering the weight
in \eqref{leqv} by one power of $r$ gives $O(V^\beta)$.
By \eqref{positive-div-phi_1}, letting $W\to\infty$ gives
\[
 E_{3,\gamma}^{>V}(u_2)\lesssim V^\beta
 +\int_{u_0}^{u_2}\int_V^\infty\int_{S^2}
 \Big[r^{\gamma-1}\big(|\phi|^2+|\Proj_0\Phi_1|^2\big)
 +u_+^{1+\sigma}r^{\gamma+4}|\phi|^{2p}\Big]\,\dd\omega\,\dd v\,\dd u .
\]
Since $u_+\lesssim v$, the preceding bound for $\Proj_0\Phi_1$
and \eqref{weak} give, after integration in $u$,
\begin{equation}\label{conclu2}
 E_{3,\gamma}^{>V}(u_2)
 \lesssim V^\beta+\int_V^\infty
 \big(V^\epsilon v^{\gamma-3}+Vv^{\beta-2}+v^{\beta-1}\big)\,\dd v
 \lesssim V^\beta .
\end{equation}
Here $\gamma-2+\epsilon<\beta$ and $\beta<0$. Integrating
\eqref{conclu2} in $u_2$ and adding the interior bound from
\eqref{leqv}--\eqref{conclu1} proves the lemma.
\end{proof}

To see why the energy of $T\phi$ decays faster, we express
$L(rT\phi)$ in terms of $\phi$ and $\Phi_1$ using the wave equation.
The coefficient of $L(r\Phi_1)$ contains $r^{-2}$. After squaring,
this lowers the required weight by four powers of $r$. We will use
the following estimate in both ranges of $p$.

\begin{Lem}\label{e2leqe1}
For $0<\gamma<2$, we have
\[
 E_{2,\gamma}(u)\lesssim E_{3,\gamma-4}(u)+E_{1,\gamma-2}^+(u)+E_{5,\gamma+2}(u).
\]
\end{Lem}
\begin{proof}
Apply $2T=L+\Lb$ to $L(r\phi)=D\Phi_1/r$. Since $[T,L]=0$,
we can differentiate the $L$ term directly and use \eqref{wave3}
for the $\Lb$ term. This gives
\[
 2L(rT\phi)=\frac{D}{r^2}L(r\Phi_1)-\frac{2-3\mu}{r}L(r\phi)
 +\frac{D}{r}\big(\Delta_{S^2}\phi-\mu\phi\big)-rD|\phi|^{p-1}\phi .
\]
Squaring and integrating with weight $r^\gamma$ gives the claim since
$\|\Delta_{S^2}\phi\|_{L^2_\omega}^2
=\sum_{i<j}\|\anggrad\Omega_{ij}\phi\|_{L^2_\omega}^2$.
\end{proof}

\begin{proof}[Proof of Proposition~\ref{final-smallp}]
Take $\gamma=p-\frac52$, $q=\gamma+1$ and $d=2q=2p-3$.
Then $0<\gamma<2p-5=2\gamma<q<2$.
Choose $\epsilon,\delta>0$ with
$\epsilon+\delta<\min\{1-\gamma,p-2\}$.
By \eqref{est2}, $E_{1,2-\delta}\lesssim1$. Interpolation with
\eqref{weak} gives $E_{1,\gamma}(u)\lesssim u^{\gamma-2+\delta}$.
Since $2p-7<\gamma-1<2p-5$ and $p-1<q+2<q+3<2p-1$,
Lemma~\ref{firstofp0phi1} gives
\[
 E_{4,\gamma-1}(u)\lesssim u^{-1-\gamma},\qquad
 E_{5,q+3}(u)+uE_{5,q+2}(u)\lesssim u^{q+4-3p+\delta}
 \lesssim u^{-2-\gamma-\epsilon}.
\]
Thus \eqref{e31} gives, for $u_2\geq u_1\geq2$,
\begin{equation}\label{decre3}
 E_{3,\gamma}(u_2)+\int_{u_1}^{u_2}(E_{3,\gamma-1}+E_{1,q})\,\dd u
 \lesssim E_{3,\gamma}(u_1)+u_1^{-\gamma}.
\end{equation}
Lemma~\ref{egama11} with $V=4U$ gives
$\int_U^{2U}E_{3,\gamma}\,\dd u\lesssim U^{1-\gamma}$.
Averaging \eqref{decre3} over $u_1\in[U,2U]$ with $u_2=4U$
bounds the integral on $[2U,4U]$ by $CU^{-\gamma}$.

\smallskip
\noindent\emph{A common step for all three propositions.}
We now deduce the decay of $E_1$ and $E_2$ from the two estimates
above. We state the argument for $1<q<2$, $d>q$ and $q-2<2p-6$,
so that we can use it again for $p\geq7/2$. Our two estimates read
\begin{equation}\label{e3gama11}
 \int_U^{2U}(E_{3,q-2}+E_{1,q})\,\dd u\lesssim U^{q+1-d},
 \qquad E_{5,q+3}(u)+uE_{5,q+2}(u)\lesssim u^{q-d-1}.
\end{equation}
Lemma~\ref{decaymethod} gives $E_1(u)\lesssim u^{-d}$ and
$E_{1,b}(u)\lesssim u^{b-d}$ for $0\leq b\leq q$.
Since $1<q<2$, Lemma~\ref{lem:flux-pointwise} with $b=q$ gives
$|\phi|\lesssim(rv)^{-1/2}u_+^{(1-d)/2}$ for $r\geq R$.

By Lemma~\ref{e2leqe1},
\begin{equation}\label{2gam1}
 E_{2,q}\lesssim E_{3,q-4}+E_{1,q-2}^++E_{5,q+2}.
\end{equation}
Using $E_{3,q-4}\leq E_{3,q-2}$ and $E_{1,q-2}^+\lesssim E_1$
first gives $\int_U^{2U}E_{2,q}\,\dd u\lesssim U^{q+1-d}$,
so $E_2(u)\lesssim u^{-d}$ by Lemma~\ref{decaymethod}.

To gain two powers of $u$ we keep the weight $r^{q-4}$ in
\eqref{2gam1}. Use $\gamma=b\in\{q-2,q-3\}$ in \eqref{e32} with $\epsilon=q-1$.
Both exponents lie in $(-2,\min\{0,2p-6\})$. For $U\leq x\leq2U$,
\[
 E(x)+E_{1,q-1}(x)\lesssim U^{q-d-1},\qquad
 \int_x^{4U} E_{5,b+5}\,\dd u\lesssim U^{b+2-d}
\]
by \eqref{e3gama11}. Averaging \eqref{e32} over these $x$ gives
\[
 \int_{2U}^{4U}E_{3,b-1}\,\dd u
 \lesssim U^{-1}\int_U^{2U}E_{3,b}\,\dd u+U^{b+2-d}.
\]
Starting from \eqref{e3gama11} and applying this twice yields
$\int_U^{2U}E_{3,q-4}\,\dd u\lesssim U^{q-d-1}$.
By \eqref{est2} with weight $r^{q-1}$, the same bound holds for
$\int_U^{2U}E_{1,q-2}^+\,\dd u$. Thus \eqref{2gam1} gives
\begin{equation}\label{e2gafinal}
 \int_U^{2U}E_{2,q}\,\dd u\lesssim U^{q-d-1}.
\end{equation}
Applying Lemma~\ref{decaymethod} with $d+2$ gives
$E_2(u)\lesssim u^{-d-2}$ and $E_{2,1}(u)\lesssim u^{-d-1}$.
Taking $q=p-\frac32$ and $d=2p-3$ proves the proposition.
\end{proof}

Thus one commutation gives the desired decay for both energies
when $p<7/2$. The argument uses the weight $r^{\gamma+1}$ for
$\Phi_1$ on $v\leq V$. At $p=7/2$ the exponent $\gamma+1=p-3/2$
reaches two, and we lose the positive angular term.

\subsection{The case $7/2\leq p<5$}\label{sec:larger-p}
For $\frac{7}{2}\leq p<5$ we seek decay of order $u^{-4}$ or faster
for $E_1$. To reach this rate we commute the equation for $r\phi$
a second time with $\frac{r^2}{D}L$. We can then lower the
weights and average in $u$ as before. The choice of weight for
$\Phi_2$ changes at $p=4$, so we state the results separately.

\begin{Prop}\label{finalof4}
For $\frac{7}{2}\leq p<4$ and $u\geq2$, we have
$E_1(u)\lesssim u^{3-2p},\quad
E_2(u)\lesssim u^{1-2p}.$
\end{Prop}

\begin{Prop}\label{finalof4-5}
  For $4\leq p<5$ and $u\geq2$, we have $E_1(u)\lesssim u^{-5},\quad
  E_2(u)\lesssim u^{-7}.$
\end{Prop}

Before estimating $\Phi_2$, we use the equation for $\Phi_1$ with
weights just below $r^2$. This improves the pointwise bound for
$\phi$, which we need for the nonlinear terms in \eqref{phi2}.
Throughout this subsection let $s=\min\{p-2,2\}$.

\begin{Lem}\label{firstoflarge-p}
For any $0<\epsilon<1$, $0\leq\gamma<2$ and $j=1,2$, we have
\begin{equation}\label{energy12}
 E_j(u)\lesssim u_+^{-4+\epsilon},\qquad E_{j,\gamma}(u)\lesssim u_+^{\gamma-4+\epsilon},\qquad E_{j,2-\epsilon}(u)\lesssim u_+^{-2}.
\end{equation}
In particular, for $r\geq R$ and $0<\delta<1/2$,
\begin{equation}\label{linfinityofphi1}
 |\phi|\lesssim (rv)^{-1/2}u_+^{-3/2+\delta}.
\end{equation}
Moreover,
\begin{equation}\label{large:first-modes}
 \begin{gathered}
 |\Proj_0\Phi_1|\lesssim r v^{-s-1}+v^{-2+\delta}r^{-1/2}
 \lesssim v^{-s+\delta}r^{-\delta},\qquad
 |\Proj_1\Phi_1|\lesssim r v^{-2}+v^{-2+\delta}r^{1/2}\lesssim v^{-1},\\
 E_{4,\gamma}(u)\lesssim u_+^{\gamma+1-2s}\qquad(-1<\gamma<2).
 \end{gathered}
\end{equation}
\end{Lem}

\begin{proof}
Let $q=2-\kappa$ with $0<\kappa<1/4$ and choose
$0<\sigma,\eta<\kappa/4$. We use \eqref{e31} twice with
$\sigma$ in place of $\epsilon$ in that estimate. For $p\geq7/2$, Lemma~\ref{firstofp0phi1} gives
\[
 E_{4,\gamma-1}(u)+u_+^{1+\sigma}E_{5,\gamma+4}(u)
 \lesssim
 \begin{cases}
 u_+^{-1-\kappa+\eta},&\gamma=q,\\
 u_+^{-2+\eta},&\gamma=q-1.
 \end{cases}
\]
Indeed the second term is $O(u_+^{\gamma+6-3p+\sigma+\eta})$.
Starting at $u_0$ with $\gamma=q$, we obtain
\begin{equation}\label{case21}
 \sup_{u\geq u_0}E_{3,2-\kappa}(u) +\int_{u_0}^\infty E_{3,1-\kappa}(u)\,\dd u\lesssim 1 .
\end{equation}

At $\gamma=q-1$ we also bound $E_{2,q}$ by
$C(E_{3,-\kappa}+E_{1,-\kappa}^++E_{5,5-\kappa})$ using
Lemma~\ref{e2leqe1}. By \eqref{est2}, \eqref{weak} and interpolation between
$E_{1,0}\lesssim u_+^{-2+\kappa/2}$ and $E_{1,2-\kappa/2}\lesssim1$,
\[
 \int_{u_1}^{u_2} E_{1,-\kappa}^+(u)\,\dd u
 \lesssim E_1(u_1)+E_{1,1-\kappa}(u_1)\lesssim u_1^{-1},
 \qquad u_2\geq u_1\geq2.
\]
Thus \eqref{e31} gives
\begin{equation}\label{case22}
 E_{3,1-\kappa}(u_2)+ \int_{u_1}^{u_2}\big(E_{3,-\kappa}+E_{1,q}+E_{2,q}\big)\,\dd u \lesssim E_{3,1-\kappa}(u_1)+u_1^{-1+\eta}.
\end{equation}
Taking $u_2=2U$ and averaging over $U/2\leq u_1\leq U$ in
\eqref{case22}, we obtain from \eqref{case21}
\[
 \int_U^{2U} E_{j,q}\,\dd u
 \lesssim U^{-1}\int_{U/2}^U E_{3,1-\kappa}\,\dd u
          +U^{-1+\eta}\lesssim U^{-1+\eta}.
\]
Apply Lemma~\ref{decaymethod} with $d=4-\kappa-\eta$ and then
Lemma~\ref{lem:flux-pointwise} with $b=2-\kappa$. Choosing $\kappa+\eta<\min\{\epsilon,2-\gamma,2\delta\}$
gives \eqref{energy12} and \eqref{linfinityofphi1}.

We now integrate \eqref{lbp0phi1} and \eqref{lbp1phi1} at fixed $v$.
Write $\rho=r(u',v)$. For $u'\leq v/2$ we have $\rho\simeq v$.
For $u'\geq v/2$ we have $u'\simeq v$ and $-\dd\rho\simeq\dd u'$.
Thus \eqref{linfinityofphi1} gives, for $\ell=0,1$,
\begin{align*}
 r^{-1}|\Proj_\ell\Phi_1|
 &\lesssim \int_{u_0}^u
 \left[\rho^{\ell-2}(\rho v)^{-1/2}(u')_+^{-3/2+\delta}
 +\rho\big((\rho v)^{-1/2}(u')_+^{-3/2+\delta}\big)^p\right]\,\dd u'\\
 &\lesssim v^{\ell-3}+v^{1-p}+
 \int_r^{Cv}\big(v^{-2+\delta}\rho^{\ell-5/2}
       +v^{-2p+p\delta}\rho^{1-p/2}\big)\,\dd\rho\\
 &\lesssim v^{\ell-3}+v^{1-p}+v^{-2+\delta}r^{\ell-3/2}.
\end{align*}
Here $\rho^{1-p/2}\lesssim1$ and $v^{1-2p+p\delta}\lesssim v^{1-p}$.
Multiplying by $r\lesssim v$ gives the two pointwise bounds in
\eqref{large:first-modes}. For $-1<\gamma<2$, choose $2\delta<\gamma+1$.
Since $\gamma+1<2s$,
\[
 E_{4,\gamma}(u)\lesssim
 \int_R^\infty r^{\gamma-2\delta}(u_++r)^{-2s+2\delta}\,\dd r
 \lesssim u_+^{\gamma+1-2s}.
\]
\end{proof}

To control the mixed term in the estimate for $\Phi_2$, we need
the Poincar\'e inequality with constant $6$. We therefore apply
the multiplier to $\Proj_{\geq2}\Phi_2$ and use the transport equations
for $\Proj_0\Phi_2$ and $\Proj_1\Phi_2$. Set
\[
 \Psi=\Proj_{\geq2}\Phi_2,\qquad
 \mathcal D(V)=\{u_0\leq u\leq V/2,\ r\geq R,\ v\leq V\}.
\]

\begin{Lem}\label{rp-phi2}
For $-1<\gamma<2$, $0<\sigma<1/4$ and $V$ large, we have
\begin{equation}\label{phi211}
\begin{split}
 &\int_{\mathcal D(V)} r^{\gamma-1}
 \big(|\Psi|^2+|\anggrad\Psi|^2\big)\,\dd r\,\dd\omega\,\dd u
 +\int_{\Hb_V^{u_0,V/2}}r^\gamma\big(|\Psi|^2+|\anggrad\Psi|^2\big)\,\dd u\,\dd\omega\\
 &\qquad\lesssim 1+\int_{\mathcal D(V)}r^{\gamma-1}
 \big(|\Phi_1|^2+u_+^{1+\sigma}r^3|\src_2|^2\big)
 \,\dd r\,\dd\omega\,\dd u.
\end{split}
\end{equation}
For $W\geq V$, we also have
\begin{equation}\label{phi221}
 \int_{u_0}^{V/2}\int_{\mathcal H_u\cap\{W<v\leq 2W\}} r^\gamma|L(r\Phi_1)|^2\,\dd r\,\dd\omega\,\dd u \lesssim W^{-1}\int_{u_0}^W E_{3,\gamma+1}^{\leq 2W}(u)\,\dd u .
\end{equation}
\end{Lem}

\begin{proof}
Applying $\Proj_{\geq2}$ to \eqref{phi2}, we obtain
\begin{equation}\label{divs2}
 r^2\Box_g\Psi=4rL\Psi-2\Psi -\frac{4M}{r-2M}rL\Psi+\frac{24M}{r}\Psi +\Proj_{\geq2}(r^2\src_2-16M\Phi_1).
\end{equation}
We apply \eqref{divs} with $\psi=\Psi$, $c=2\gamma$ and $f$ as
in the proof of Lemma~\ref{basic}. Substituting \eqref{divs2} into \eqref{QQ}
and using $rL\Psi=L(r\Psi)-D\Psi$, we find that the quadratic
terms in the square brackets are, up to
$O(\mu)(|L(r\Psi)|^2+\Psi^2+|\anggrad\Psi|^2)$,
\[
 (5-\gamma)|L(r\Psi)|^2+(2\gamma+3)|L(r\Psi)-(2-\gamma)\Psi|^2
 +(2-\gamma)(|\anggrad\Psi|^2-6\Psi^2).
\]
The first two squares control $|L(r\Psi)|^2+\Psi^2$ for $-1<\gamma<2$.
The last term has nonnegative integral since $\Proj_0\Psi=\Proj_1\Psi=0$ and
\begin{equation}\label{poincare2}
 \int_{S^2}|\anggrad\Psi|^2\,\dd\omega\geq 6\int_{S^2}\Psi^2\,\dd\omega .
\end{equation}
Together they also control the angular derivative. In the source terms
we may drop the projections by orthogonality to $L(r\Psi)$.
We estimate the term involving $\Phi_1$ by Young's inequality and use
$-f'=\sigma u_+^{-1-\sigma}$ to get
\[
 2fDr^{\gamma+1}|L(r\Psi)|\,|\src_2|
 \leq -\tfrac12 f'r^\gamma |L(r\Psi)|^2+
 C_\sigma u_+^{1+\sigma}r^{\gamma+2}|\src_2|^2.
\]
Thus for large $r$,
\begin{equation}\label{divsphi2}
 \begin{split}
 \int_{S^2}\mathcal Q\,\dd\omega
 &\geq c_\gamma r^{\gamma-1}\int_{S^2}
 \big(|L(r\Psi)|^2+\Psi^2+|\anggrad\Psi|^2\big)\,\dd\omega\\
 &\quad-C_{\gamma,\sigma}r^{\gamma-1}\int_{S^2}
 \big(|\Phi_1|^2+u_+^{1+\sigma}r^3|\src_2|^2\big)\,\dd\omega .
 \end{split}
\end{equation}
The boundary flux in \eqref{phi211} is controlled by \eqref{poincare2}
since $6+D\gamma(1-2\gamma)+\mu=(2-\gamma)(2\gamma+3)+O(\mu)>0$.

Integrate \eqref{divs} on $\mathcal D(V)$ with the cutoff of
Lemma~\ref{rp-weight-phi1}. The initial flux vanishes. On $R\leq r\leq R'$
we take $\partial_r$ at fixed $t$ and $\omega$ and use \eqref{highLE} and
\[
 D\partial_r^2\phi=D^{-1}T^2\phi -\frac{2-\mu}{r}\partial_r\phi-r^{-2}\Delta_{S^2}\phi +|\phi|^{p-1}\phi .
\]
This gives the spacetime $L^2$ bound for $\partial_r^2\phi$.
Applying $T$ and $\Omega_{ij}$ first and then using the $r$-derivative
of the equation gives the bounds for the third derivatives.
These control the cutoff errors and the left side of \eqref{phi211}
on this region, proving \eqref{phi211}.
Finally, \eqref{phi221} follows from $r\simeq W$ for
$u\leq V/2$ and $W<v\leq2W$ with $W\geq V$.
\end{proof}

It remains to bound $\Proj_{\leq1}\Phi_2$ and $\src_2$.
The transport equations for $\Proj_\ell\Phi_2$ involve $\Proj_\ell\src_1$
for $\ell=0,1$, so we estimate these terms together.

\begin{Lem}\label{error-phi2}
For $u\geq u_0$, $r\geq R$, $\ell=0,1$ and $0<\delta<1/2$, we have
\begin{equation}\label{large:low}
 |\Proj_\ell\src_1| \lesssim r^{-s}(rv)^{-1/2}u_+^{-3/2+\delta},\qquad |\Proj_\ell\Phi_2|\lesssim v^{-s+\delta}r^{1-\delta}.
\end{equation}
For large $V$ and $2s-3<\gamma<2$ this gives
\begin{equation}\label{large:lowtrunc}
 \int_{\mathcal D(V)} r^{\gamma-1}|\Proj_{\leq1}\Phi_2|^2\,\dd r\,\dd\omega\,\dd u
 +\int_{\Hb_V^{u_0,V/2}}r^\gamma|\Proj_{\leq1}\Phi_2|^2\,\dd u\,\dd\omega
 \lesssim V^{\gamma+3-2s}.
\end{equation}
For $-1<\gamma<2s-3$ we have
\begin{equation}\label{large:lowcone}
 \int_{\mathcal H_u} r^\gamma |\Proj_{\leq1}\Phi_2|^2\,\dd r\,\dd\omega
 \lesssim u_+^{\gamma+3-2s}.
\end{equation}
For $-1<\gamma<\min\{2,2p-6\}$ and any $V$,
\begin{equation}\label{large:source}
 \int_{\mathcal H_u^{\leq V}} r^{\gamma+2}|\src_2|^2\,\dd r\,\dd\omega \lesssim u_+^{-4}\big(E_{3,\gamma+6-2p}+E_{1,\gamma+8-2p}\big) +(4-p)^2 E_{5,\gamma+6}^{\leq V}.
\end{equation}
\end{Lem}

\begin{proof}
To estimate $\Proj_\ell(|\phi|^{p-1}\Phi_1)$ we need all modes of $\Phi_1$.
By \eqref{energy12} and the definition of $\Phi_1$, we can choose
$r_1\in[R,2R]$ with $\|r_1\Phi_1(u,r_1,\cdot)\|_{L^2_\omega}\lesssim 1$.
Integrating along $\mathcal H_u$ from $r_1$ and using \eqref{case21}
with $0<\kappa<1/4$, we obtain
\[
 \|r\Phi_1(u,r,\cdot)\|_{L^2_\omega} \lesssim 1+ \left(\int_R^\infty\rho^{-2+\kappa}\,\dd\rho\right)^{1/2} E_{3,2-\kappa}(u)^{1/2}\lesssim 1.
\]
For $\ell=0,1$, we use $|\Proj_\ell w|\lesssim\|w\|_{L^2_\omega}$
and \eqref{linfinityofphi1} to get
\[
 |\Proj_\ell\src_1|
 \lesssim \big(r^{-2}+r^{-1}\|\phi\|_{L^\infty_\omega}^{p-2}
                 +r\|\phi\|_{L^\infty_\omega}^{p-1}\big)
                 \|\phi\|_{L^\infty_\omega}
 \lesssim r^{-s}(rv)^{-1/2}u_+^{-3/2+\delta}.
\]

Integrating \eqref{lbp0phi2} and \eqref{lbp1phi2} at fixed $v$ gives,
with $\rho=r(u',v)$,
\[
 r^{-3}|\Proj_\ell\Phi_2|
 \lesssim \int_{u_0}^u \big(\rho^{-3-\ell}|\Proj_\ell\Phi_1|
       +\rho^{-1}|\Proj_\ell\src_1|\big)\,\dd u'.
\]
By \eqref{large:first-modes}, $\rho^{-\ell}|\Proj_\ell\Phi_1|
\lesssim v^{-s+\delta}\rho^{-\delta}$ for both $\ell=0,1$.
For the term containing $\Proj_\ell\src_1$ we split at $u'=v/2$ as before. This gives
\[
 r^{-3}|\Proj_\ell\Phi_2|\lesssim
 v^{-s+\delta}\int_r^\infty\rho^{-3-\delta}\,\dd\rho
 +v^{-s-2}+v^{-2+\delta}r^{-s-1/2}
 \lesssim v^{-s+\delta}r^{-2-\delta}
\]
since $3/2\leq s\leq2$, $0<\delta<1/2$ and $r\lesssim v$.
To prove \eqref{large:lowtrunc}, note that $r\simeq V$ on
$\Hb_V^{u_0,V/2}$, so the boundary term is at most
$CV^{\gamma+3-2s}$. For the spacetime term, we use
$v\simeq u_++r$ and integrate first in $u$,
\[
 \int_R^{CV} r^{\gamma+1-2\delta} \int_{u_0}^\infty (u_++r)^{-2s+2\delta}\,\dd u\,\dd r \lesssim \int_R^{CV} r^{\gamma+2-2s}\,\dd r \lesssim V^{\gamma+3-2s}.
\]
Similarly, \eqref{large:lowcone} follows from
\[
 \int_R^\infty r^{\gamma+2-2\delta}(u_++r)^{-2s+2\delta}\,\dd r \lesssim u_+^{\gamma+3-2s}\qquad(-1<\gamma<2s-3).
\]

For the term involving $\Phi_1^2$ in $\src_2$, the
Gagliardo--Nirenberg inequality on $S^2$ gives
\[
 \int_{S^2}\Phi_1^4\,\dd\omega
 \lesssim \int_{S^2}\Phi_1^2\,\dd\omega
 \int_{S^2}\big(\Phi_1^2+|\anggrad\Phi_1|^2\big)\,\dd\omega
 \lesssim r^{-2}\int_{S^2}\big(\Phi_1^2+|\anggrad\Phi_1|^2\big)\,\dd\omega.
\]
For the proof of \eqref{large:source}, fix \(0<\delta<1/6\), so that $(3-2\delta)(p-2)\geq4$. Using
$|\phi|\lesssim r^{-1}u_+^{-3/2+\delta}$ in \eqref{phi2}, we obtain
\begin{align*}
 r^{\gamma+2}\int_{S^2}|\src_2|^2\,\dd\omega
 &\lesssim u_+^{-4}r^{\gamma+4-2p}
 \int_{S^2}\big(\Phi_2^2+r^2\Phi_1^2+|\anggrad\Phi_1|^2\big)\,\dd\omega\\
 &\quad +(4-p)^2r^{\gamma+6}\int_{S^2}|\phi|^{2p}\,\dd\omega.
\end{align*}
Integrating in $r$ gives \eqref{large:source} since
$\Phi_2=\frac{r}{D}L(r\Phi_1)$ and the rotations commute with
$\frac{r}{D}L$.
\end{proof}

We can now see why we need two ranges of $p$. By
\eqref{linfinityofphi1}, for $\beta<2p-1$ and $\eta>0$,
\begin{equation}\label{large:pure}
 E_{5,\beta}(u)\lesssim_\eta u_+^{-3p+\eta} \int_R^\infty r^{\beta-2p}\,\dd r \lesssim_{\eta,\beta,p}u_+^{-3p+\eta}.
\end{equation}
At $\gamma=1$ the last term in \eqref{large:source} is
$(4-p)^2 E_{5,7}^{\leq V}$. It vanishes for every finite $V$ at
$p=4$, and \eqref{large:pure} bounds it uniformly in $V$ for $p>4$.
For $7/2\leq p<4$ we use $\gamma=p-3$ and truncate at $v=V$
as in Section~\ref{sec:smaller-p}.
Even with this lower weight we have $\gamma+6=p+3>2p-1$.

\begin{Lem}\label{gp3}
For $\frac{7}{2}\leq p<4$, $\gamma=p-3$, $V$ large and $2\leq u_1\leq V/2$ we have
\begin{align*}
 \int_{u_0}^{V/2} E_{3,\gamma+1}^{\leq V}(u)\,\dd u
 &\lesssim V^{\gamma+7-2p},\qquad
 \int_{u_0}^{V/2}E_{3,\gamma}^{>V}(u)\,\dd u\lesssim V^{\gamma+6-2p},\\
 \int_{u_1}^{V/2} E_{3,\gamma}^{\leq V}(u)\,\dd u
 &\lesssim E_{3,\gamma+1}^{\leq V}(u_1)+u_1^{\gamma+6-2p}.
\end{align*}
\end{Lem}

\begin{proof}
We apply \eqref{phi211} with $\gamma=p-3$. Since $\gamma+1=s<2$,
\eqref{energy12} gives
\[
 \int_{\mathcal D(V)}r^{\gamma-1}|\Phi_1|^2\,\dd r\,\dd\omega\,\dd u
 \lesssim \int_{u_0}^{V/2}E_{1,s}(u)\,\dd u\lesssim1 .
\]
In \eqref{large:source}, $E_{3,3-p}+E_{1,5-p}\lesssim1$ by
\eqref{case21} and \eqref{energy12}. It remains to bound $E_{5,p+3}^{\leq V}$.
For sufficiently small $\eta>0$, \eqref{linfinityofphi1} gives
\[
 E_{5,p+3}^{\leq V}(u) \lesssim_\eta u_+^{-3p+\eta}\int_R^{CV} r^{3-p}\,\dd r \lesssim_p u_+^{-3p+\eta} V^{4-p}.
\]
Thus the right side of \eqref{phi211} is $O(V^{4-p})$ after
integration in $u$. Since $\gamma>2s-3$ and $\gamma+3-2s=4-p$,
\eqref{large:lowtrunc} gives the same bound for $\Proj_{\leq1}\Phi_2$
and $\anggrad\Proj_{\leq1}\Phi_2$. Using $\Phi_2=\frac rD L(r\Phi_1)$,
we obtain
\begin{equation}\label{c11}
 \int_{u_0}^{V/2}E_{3,\gamma+1}^{\leq V}(u)\,\dd u+
 \int_{\Hb_V^{u_0,V/2}}r^\gamma
 \big(|\Phi_2|^2+|\anggrad\Phi_2|^2\big)\,\dd u\,\dd\omega
 \lesssim V^{4-p}.
\end{equation}
For the second estimate we apply \eqref{phi221} with $W=2^kV$,
$k\geq0$. Using \eqref{c11} with $V$ replaced by $2W$ and summing
in $k$ gives
\[
 \int_{u_0}^{V/2}E_{3,\gamma}^{>V}(u)\,\dd u
 \lesssim\sum_{k=0}^\infty (2^kV)^{3-p}
 \lesssim V^{3-p}=V^{\gamma+6-2p}.
\]

For the third estimate we use \eqref{phi1-trunc} with exponent
$\gamma+1=s$. By \eqref{est2}, \eqref{energy12} and \eqref{large:pure}
with $\gamma+5=p+2<2p-1$, we have
\[
 \int_{u_1}^{V/2} E^{\leq V}_{3,\gamma}\,\dd u
 \lesssim E^{\leq V}_{3,\gamma+1}(u_1)+u_1^{3-p}
 +\int_{\Hb_V^{u_1,V/2}} r^{\gamma+1}|\Proj_0\Phi_1|^2\,\dd u\,\dd\omega
 +\int_{u_1}^{V/2} E_{4,\gamma}\,\dd u .
\]
Since $r\simeq V$ on $\Hb_V^{u_1,V/2}$, \eqref{large:first-modes}
bounds the last two terms by
$C(V^{3-p}+\int_{u_1}^{V/2}u^{2-p}\,\dd u)\lesssim u_1^{3-p}$.
\end{proof}

The two propositions differ in how we estimate the weighted flux
of $\Phi_1$. We give this step separately for each range and then
prove the decay of $E_1$ and $E_2$ for both ranges together.

\begin{proof}[Proof of Propositions~\ref{finalof4} and~\ref{finalof4-5}]
For both ranges of $p$ we prove
\begin{equation}\label{large:common}
 \int_U^{2U} E_{3,q-1}(u)\,\dd u\lesssim U^{q+2-d},\qquad
 d=2s+1,\qquad
 q=\begin{cases}
 s,&7/2\leq p<4,\\
 3/2,&4\leq p<5 .
 \end{cases}
\end{equation}
We first simplify \eqref{e31}. For $0<\gamma<2$, \eqref{large:first-modes}
gives $E_{4,\gamma-1}(u)\lesssim u^{\gamma-2s}$. Since $\gamma-2s<-1$
and $\gamma+4<2p-1$, \eqref{energy12} and \eqref{large:pure} give,
for $y\geq x\geq2$,
\begin{equation}\label{e31mono}
 E_{3,\gamma}(y)+\int_x^y(E_{3,\gamma-1}+E_{1,\gamma+1})\,\dd u
 \lesssim E_{3,\gamma}(x)+x^{\gamma+1-2s}.
\end{equation}

\smallskip
\noindent\emph{The case $7/2\leq p<4$.}
Let $\gamma=p-3$. By \eqref{c11} there is some
$x\in[V/8,V/4]$ with $E_{3,\gamma+1}^{\leq V}(x)\lesssim V^{3-p}$.
The last two estimates of Lemma~\ref{gp3} now give
\[
 \int_{V/4}^{V/2} E_{3,\gamma}(u)\,\dd u
 \lesssim E_{3,\gamma+1}^{\leq V}(x)+V^{3-p}\lesssim V^{3-p}.
\]
Taking $V=4U$ gives \eqref{large:common} since $\gamma=q-1$
and $3-p=q+2-d$.

\smallskip
\noindent\emph{The case $4\leq p<5$.}
We take $\gamma=1$ in \eqref{phi211}. To control the integral of
$|\Phi_1|^2$ we first need $\int_{u_0}^\infty E_{1,2}\,\dd u\lesssim1$.
This follows from \eqref{e31mono} with $\gamma=1$ for $u\geq2$
and from \eqref{e31} on $[u_0,2]$.

Letting $V\to\infty$ in \eqref{phi211}, we obtain
\begin{equation}\label{e32r}
 \int_{u_0}^\infty\!\int_{\mathcal H_u}
 (|\Psi|^2+|\anggrad\Psi|^2)\,\dd r\,\dd\omega\,\dd u
 \lesssim 1+\int_{u_0}^\infty u_+^{1+\sigma}
 \int_{\mathcal H_u} r^3|\src_2|^2\,\dd r\,\dd\omega\,\dd u .
\end{equation}
The right side is bounded by \eqref{large:source}. Indeed,
$E_{3,7-2p}+E_{1,9-2p}\lesssim1$ by \eqref{case21} and \eqref{energy12}.
The last term in \eqref{large:source} vanishes for $p=4$ before
we pass to the limit, and for $p>4$ we use \eqref{large:pure} with
$7<2p-1$.

For $\Proj_{\leq1}\Phi_2$, \eqref{large:lowcone} with $\gamma=0$
gives only $O(u^{-1})$ on each cone. To avoid a logarithmic loss
we integrate over $[u_1,2u_1]$, where $\int_{u_1}^{2u_1}u^{-1}\,\dd u=\log 2$.
Since $E_{3,2}(u)=\int_{\mathcal H_u}D^2|\Phi_2|^2\,\dd r\,\dd\omega$,
this and \eqref{e32r} give
\begin{equation}\label{large:dyad}
 \int_{u_1}^{2u_1}E_{3,2}(u)\,\dd u\lesssim 1\qquad (u_1\geq 2).
\end{equation}

To avoid the endpoint $\gamma=2$ in \eqref{e31}, we interpolate
before passing from the integral bound to a bound on each cone. Taking $\gamma=3/2$, $y=4U$
in \eqref{e31mono}, averaging in $x$ over $[U,2U]$ and interpolating
between weights $r^{1/2}$ and $r^2$, we obtain
\begin{align*}
 \int_{2U}^{4U} E_{3,1/2}\,\dd u
 &\lesssim U^{-1}\int_U^{2U} E_{3,3/2}\,\dd u+U^{-3/2}\\
 &\lesssim U^{-1}\left(\int_U^{2U}E_{3,1/2}\,\dd u\right)^{1/3}
 \left(\int_U^{2U}E_{3,2}\,\dd u\right)^{2/3}+U^{-3/2}.
\end{align*}
Thus for $\mathcal A(U)=U^{3/2}\int_U^{2U}E_{3,1/2}\,\dd u$,
\eqref{large:dyad} and Young's inequality give
\[
 \mathcal A(2U)\leq C\big(1+\mathcal A(U)^{1/3}\big)\leq \tfrac12 \mathcal A(U)+C'.
\]
Since $\mathcal A$ is bounded on $[2,4]$ by \eqref{case21}, iteration gives
$\mathcal A(U)\lesssim1$ for all $U\geq2$. This is \eqref{large:common} for $q=3/2$.

\smallskip
\noindent\emph{Conclusion for both ranges.}
Take $\gamma=q-1$ in \eqref{e31mono}. Since $\gamma+1-2s=q+1-d$,
\eqref{large:common} and Lemma~\ref{decaylemma}\,\textup{(i)}
give $E_{3,q-1}(u)\lesssim u^{q+1-d}$. Thus \eqref{e31mono} on
$[U,2U]$ gives
\begin{equation}\label{large:descent}
 \int_U^{2U}(E_{3,q-2}+E_{1,q})\,\dd u\lesssim U^{q+1-d}.
\end{equation}
This is the first bound in \eqref{e3gama11}. For the second, use
\eqref{large:pure} with $q+3<2p-1$ and $\eta>0$ small to get
\begin{equation}\label{large:Teqn}
 E_{5,q+3}(u)+uE_{5,q+2}(u)
 \lesssim_\eta u^{1-3p+\eta}\lesssim u^{q-d-1}.
\end{equation}
Since $1<q<2$, $d>q$ and $q-2<2p-6$, the argument from
\eqref{e3gama11} to \eqref{e2gafinal} in the proof of
Proposition~\ref{final-smallp} gives $E_1(u)\lesssim u^{-d}$
and $E_2(u)\lesssim u^{-d-2}$.
\end{proof}

This proves the energy estimates in the full range of $p$.
The faster decay of $E_2$ will allow us to extend the pointwise
bound from $r\geq u$ to the interior of the cone.

\section{Pointwise decay inside a timelike cone}\label{sec:interior}

\begin{proof}[Proof of Theorem~\ref{thm:pointwise-decay}]
Part~\textup{(1)} follows from Propositions~\ref{final-smallp},
\ref{finalof4} and~\ref{finalof4-5}. For part~\textup{(2)}, let $a=\min\{p-1,3\}$.
Section~\ref{sec:energy-decay} also gives $E_{1,b}(u)\lesssim u_+^{b+1-2a}$
for some $1<b<2$. Applying Lemma~\ref{lem:flux-pointwise} with
$d=2a-1$, we obtain on $\Sigma_u$ for large $u$
\begin{equation}\label{pointwise1}
 E_1(u)\lesssim u^{1-2a},\quad E_2(u)\lesssim u^{-1-2a},\quad
 |\phi|\lesssim
 \begin{cases}
 u^{1/2-a},& r_0\leq r\leq R,\\
 (rv)^{-1/2}u^{1-a},& r\geq R.
 \end{cases}
\end{equation}
For $r\geq u$ we have $v\simeq r$, so \eqref{pointwise1} gives
\eqref{mainPt}. To prove $|\phi|\lesssim u^{-a}$ for $r\leq u$,
we use the decay of $E_2$ in an elliptic estimate and then apply
a local energy estimate near the horizon.

\smallskip
\noindent\emph{The elliptic estimate.}
As in \cite[Section~2.3 and Lemma~7.9]{stefanos18:vector}, we use smooth spacelike
hypersurfaces $\mathcal S_\tau$ extending to null infinity. Set
\[
 \mathcal S_\tau=\{2v=2\tau+R^*+\lambda_1(r)\},\qquad
 \lambda_1=\lambda\quad(r\leq R),\qquad
 \lambda_1'=\frac{2-\alpha}{D}\quad(r\geq R),
\]
where $0<\alpha\leq1$ is smooth, equals one near $R$ and equals
$(R/r)^2$ for $r\geq2R$. Then $\mathcal S_\tau$ agrees with
$\Sigma_\tau$ for $r\leq R$. For $r\geq R$ the retarded time $u$
on $\mathcal S_\tau$ satisfies
\[
 0\leq \tau-u=\tfrac12(2r^*-\lambda_1(r)-R^*)
 =\tfrac12\int_R^r\frac{\alpha(\rho)}{D(\rho)}\,\dd\rho\leq C_0 ,
\]
with $C_0$ independent of $\tau$ and $r$.

On $\mathcal S_\tau$ let $\rho=r$ and take $\partial_\rho$ at fixed
$(\tau,\omega)$. We write $w(r)$ for the restriction of $w$ to
the sphere of radius $r$ on this slice. For $w=\phi,T\phi$ and large
$\tau$ we claim that
\begin{equation}\label{smooth-flux}
 \int_{\mathcal S_\tau\cap\{r\geq R\}}
 \big(r^2|\partial_\rho w|^2+\alpha r^2|Tw|^2+|w|^2\big)
 \,\dd\rho\,\dd\omega
 \lesssim E[w](\Sigma_{\tau-C_0}).
\end{equation}
Indeed, in $(t,r^*)$ the slope of the slice for $r\geq R$ is
$1-\alpha$. The flux density of the Killing field $T$ with respect
to $\dd\rho\,\dd\omega$ is
\[
 \frac{r^2}{4D}\big((2-\alpha)|Lw|^2+\alpha|\Lb w|^2\big)
 +\tfrac12 |\anggrad w|^2 .
\]
This controls the first two terms in \eqref{smooth-flux}, since
$D\partial_\rho=\partial_{r^*}+(1-\alpha)T$.

In \eqref{eq:energy:id} take $k=\xi=0$, $m=0$ and $X=(1+r^{-\delta})T$,
$0<\delta<\min\{2p-5,1/2\}$, cutting off $X$ smoothly on $[4M,R]$.
The cutoff errors are bounded by \eqref{localLE}. For $r\geq R$
the deformation term is
$\frac{\delta}{4}r^{-1-\delta}(|\Lb w|^2-|Lw|^2)$.
Since $2T=L+\Lb$ and $|\Box_g w|\lesssim|\phi|^{p-1}|w|$, we have
\[
 |Xw\,\Box_g w|\leq \tfrac{\delta}{8}r^{-1-\delta}|\Lb w|^2
 +C_\delta\big(r^{-1-\delta}|Lw|^2+r^{1+\delta}|\phi|^{2p-2}|w|^2\big).
\]
We absorb the first term. By \eqref{weak},
$r^{3+\delta}|\phi|^{2p-2}\lesssim r^{5+\delta-2p}\lesssim1$.
Thus the remaining terms, including the volume factor $2Dr^2$,
are controlled by the fluxes on $\mathcal H_s$, $\tau-C_0\leq s\leq \tau$.
Integrating from $\Sigma_{\tau-C_0}$ to $\mathcal S_\tau$ and dropping the
nonnegative flux at $v=V$ gives the derivative bounds as $V\to\infty$,
since $E[w](\Sigma_s)\lesssim E[w](\Sigma_{\tau-C_0})$ for
$\tau-C_0\leq s\leq\tau$.
For $R_1>R$, \eqref{trace} on the cone through $r=R_1$ on $\mathcal S_\tau$
gives $R_1\|w(R_1)\|_{L^2_\omega}^2\lesssim E[w](\Sigma_{\tau-C_0})$.
Integrating $\partial_\rho(r|w|^2)$ from $R$ to $R_1$ and applying
Cauchy--Schwarz gives
\[
 \int_R^{R_1}\!\int_{S^2}|w|^2\,\dd\omega\,\dd\rho
 \leq 2R_1\|w(R_1)\|_{L^2_\omega}^2
 +4\int_R^{R_1}\!\int_{S^2}r^2|\partial_\rho w|^2\,\dd\omega\,\dd\rho .
\]
Letting $R_1\to\infty$ proves \eqref{smooth-flux}.

We now use \eqref{smooth-flux} in the elliptic estimate.
Since $\partial_\rho=(\partial_r)_v+\lambda_1'T$, the equation
on $\mathcal S_\tau$ takes the form
\begin{equation}\label{elliptic-op}
\begin{split}
 \frac{1}{r^2}\big(\partial_\rho(Dr^2\partial_\rho\phi)+\Delta_{S^2}\phi\big)
 ={}&2(D\lambda_1'-1)\partial_\rho T\phi
 +\lambda_1'(2-D\lambda_1')T^2\phi\\
 &+\left(\frac{\partial_\rho(Dr^2\lambda_1')}{r^2}-\frac2r\right)T\phi
 +|\phi|^{p-1}\phi .
\end{split}
\end{equation}
The coefficients are smooth across $r=2M$. In particular, the
coefficient of $T^2\phi$ is bounded on $[r_0,R]$ and is
$O(\alpha)$ for $r\geq R$. The coefficient of $T\phi$ is $O(r^{-1})$.

On $\mathcal S_\tau$ set $\phi_\chi=\chi(r/\tau)\phi$, with $\chi$ smooth,
equal to one on $[0,1]$ and zero on $[2,\infty)$.
The cutoff errors in \eqref{elliptic-op} are supported on $\tau\leq r\leq2\tau$
and bounded by $C(\tau^{-1}|\partial_\rho\phi|+\tau^{-2}|\phi|)$.
For the nonlinear term, \eqref{pointwise1} gives
\[
 \int_{2M}^{2\tau}\!\int_{S^2}r^2|\phi|^{2p}\,\dd\omega\,\dd\rho
 \lesssim \tau^{-p(2a-1)}\int_{2M}^{2\tau}r^{2-p}\,\dd r
 \lesssim \tau^{1-p(2a-1)}\lesssim \tau^{-2a-1},
\]
since $p>5/2$ and $p(2a-1)>2a+2$.
Combining \eqref{smooth-flux} and \eqref{elliptic-op}
with the energy bounds on $r\leq R$, we obtain
\begin{equation}\label{elliptic-rhs}
 \int_{2M}^\infty\!\int_{S^2}
 \frac{|\partial_\rho(Dr^2\partial_\rho\phi_\chi)+\Delta_{S^2}\phi_\chi|^2}{r^2}
 \,\dd\omega\,\dd\rho
 \lesssim E_2(\tau-C_0)+\tau^{-2}E_1(\tau-C_0)+\tau^{-2a-1}
 \lesssim \tau^{-2a-1}.
\end{equation}

We claim that this implies
\begin{equation}\label{elliptic1}
 \int_{2.2M}^\infty\!\int_{S^2}
 \Big(|\partial_\rho\phi_\chi|^2+r^2|\partial_\rho^2\phi_\chi|^2+
 r^{-2}|\Delta_{S^2}\phi_\chi|^2+|\anggrad\partial_\rho\phi_\chi|^2\Big)
 \,\dd\omega\,\dd\rho\lesssim \tau^{-2a-1}.
\end{equation}
To see this, put $Y=\anggrad\phi_\chi$ and expand the square in
\eqref{elliptic-rhs}. Integrating by parts in $\rho$ and on $S^2$ gives
\[
 \int_{2M}^\infty\!\int_{S^2}
 \Big(r^2D^2|\partial_\rho^2\phi_\chi|^2+2D^2|\partial_\rho\phi_\chi|^2+
 2D|\partial_\rho Y|^2+
 r^{-2}\big(|\Delta_{S^2}\phi_\chi|^2+2(2\mu-1)|Y|^2\big)\Big)
 \,\dd\omega\,\dd\rho .
\]
The boundary terms vanish since $D(2M)=0$ and $\phi_\chi$ has compact support.
To control the last term, use $\partial_\rho(D/r)=(2\mu-1)/r^2$.
With the same domain and measure,
\[
 \iint\left(2D|\partial_\rho Y|^2+\frac{2(2\mu-1)}{r^2}|Y|^2\right)
 =\iint\left(2D\left|\partial_\rho Y-\frac{Y}{2r}\right|^2
              +\frac{5\mu-3}{2r^2}|Y|^2\right).
\]
Since $2\|Y\|_{L^2_\omega}^2\leq\|\Delta_{S^2}\phi_\chi\|_{L^2_\omega}^2$,
at least one quarter of the $r^{-2}|\Delta_{S^2}\phi_\chi|^2$ integral
remains. The square then controls $D^{1/2}\partial_\rho Y$ since
$r^{-1}Y$ is already bounded in $L^2$. As $D$ is bounded below for $r\geq2.2M$, we obtain
\eqref{elliptic1}.

\smallskip
\noindent\emph{Pointwise decay away from the horizon.}
At $r=\tau$ on $\mathcal S_\tau$ we have $u=\tau+O(1)$, so
\eqref{pointwise1} gives $|\phi|\lesssim\tau^{-a}$. Integrating
in $\rho$ from $r=\tau$ and using \eqref{elliptic1}, we obtain
\[
 \sup_{2.2M\leq r\leq2\tau}\|\phi_\chi(r)\|_{L^2_\omega}
 \leq \|\phi_\chi(\tau)\|_{L^2_\omega}
 +\sqrt{2\tau}\left(\int_{2.2M}^{2\tau}\!\int_{S^2}
 |\partial_\rho\phi_\chi|^2\,\dd\omega\,\dd\rho\right)^{1/2}
 \lesssim \tau^{-a}.
\]
For $2.2M\leq r\leq \tau$, apply $H^2([1,2]\times S^2)\subset L^\infty$
to $\phi_\chi(rx,\omega)$. Using \eqref{elliptic1} for the derivatives gives
\begin{equation}\label{interior-bound}
 \|\phi(r)\|_{L^\infty_\omega}^2
 \lesssim r^{-1}\int_r^{2r}\|\phi_\chi(\rho)\|_{L^2_\omega}^2\,\dd\rho
          +r \tau^{-2a-1}\lesssim \tau^{-2a}.
\end{equation}

\smallskip
\noindent\emph{Near the event horizon.}
Here we use the local energy estimate of
\cite[Theorem~1.2]{Tataru10:Strich:Schwarz}. Choose a new cutoff
$\chi_0(r)$ equal to one for $r\leq2.2M$ and zero for $r\geq2.4M$.
The support stays away from the photon sphere $r=3M$. In fact,
$|1-3M/r|\geq1/4$ there, so the local energy estimate has no loss
from trapping. For $w=\phi$ or $\Omega_{ij}\phi$ we have
\[
 \Box_g(\chi_0 w)=\chi_0\Box_g w+2\nabla^\alpha\chi_0\,\partial_\alpha w
                  +(\Box_g\chi_0)w .
\]
On $\widetilde\Sigma_{2\tau+R^*}$ we have
$\|\chi_0w\|_{L^2_{\mathbf x}}^2\lesssim E_1(\tau)$.
Since $|\Box_g w|\lesssim|\phi|^{p-1}|w|$, \eqref{pointwise1} gives
\[
 \|\chi_0\Box_g w\|_{L^2_{\mathbf x}}^2
 \lesssim \tau^{-(p-1)(2a-1)}E_1(\tau)
 \lesssim \tau^{-p(2a-1)}\lesssim \tau^{-2a-1}.
\]
On $2.2M\leq r\leq2.4M$ the two foliations agree. Thus
\eqref{elliptic1} and the bound for $E_2$ give
\[
 \int_{2.2M}^{2.4M}\!\int_{S^2}\left(|\partial\phi|^2+
 \sum_{i<j}(|\Omega_{ij}\phi|^2+|\partial\Omega_{ij}\phi|^2)\right)
 \,\dd\omega\,\dd r\lesssim \tau^{-2a-1}.
\]
For $(\Box_g\chi_0)\phi$ we use \eqref{interior-bound}. It follows that
\[
 \|\Box_g(\chi_0\phi)\|_{L^2_{\mathbf x}}^2\lesssim \tau^{-2a},\qquad
 \|\Box_g(\chi_0\Omega_{ij}\phi)\|_{L^2_{\mathbf x}}^2\lesssim \tau^{-2a-1}.
\]
Applying the local energy estimate on
$2\tau_1+R^*\leq\tv\leq2\tau_2+R^*$ and using $\dd\tv=2\,\dd\tau$, we obtain
\[
 E[\chi_0 w](\Sigma_{\tau_2})+\int_{\tau_1}^{\tau_2}E[\chi_0 w](\Sigma_\tau)\,\dd\tau
 \lesssim E[\chi_0 w](\Sigma_{\tau_1})
 +\int_{\tau_1}^{\tau_2}\|\Box_g(\chi_0 w)\|_{L^2_{\mathbf x}}^2\,\dd\tau .
\]
Here we drop the nonnegative flux through $r=r_0$ and use the
Poincar\'e inequality in $r$, since $\chi_0 w$ vanishes at $r=2.4M$.
Lemma~\ref{decaylemma}\,\textup{(ii)} now gives
\[
 E[\chi_0\phi](\Sigma_\tau)\lesssim \tau^{-2a},\qquad
 E[\chi_0\Omega_{ij}\phi](\Sigma_\tau)\lesssim \tau^{-2a-1}.
\]
By \eqref{trace} and Sobolev embedding on $S^2$, we have
$|\phi|\lesssim \tau^{-a}$ for $r_0\leq r\leq2.2M$.

For $r_0\leq r\leq R$, this and \eqref{interior-bound} give
$|\phi|\lesssim(1+\tv)^{-a}$ since $\tv=2\tau+R^*$.
For $5M<r\leq R$ we also have $u_+\simeq v_+\simeq1+\tv$.
Finally, for $R\leq r\leq u$ the slice $\mathcal S_\tau$ through
the point satisfies $0\leq\tau-u\leq C_0$. Thus $r\leq\tau$ and
\eqref{interior-bound} gives
$|\phi|\lesssim\tau^{-a}\leq u^{-a}\simeq v^{-1}u^{1-a}$.
For bounded $u$ the result follows from \eqref{weak}, and for
$r\geq R$, $u<u_0$ the solution vanishes by finite speed of propagation.
\end{proof}

\section{Sharpness of the pointwise decay estimates}\label{sec:sharpness}

To prove Theorem~\ref{thm:sharp}, fix $0\leq h\in C_c^\infty((0,1))$,
$h\not\equiv0$. Choose $B>0$ large, $R^*>B+1$ and $\epsilon>0$ small.
On $\widetilde\Sigma_0$ take
\begin{equation}\label{sharp:data}
 \phi_0(r)=\frac{\epsilon}{r}h(r^*-B),\qquad
 \phi_1(r)=-\frac{\epsilon}{r}h'(r^*-B)
\end{equation}
for $r>2M$ and extend both functions by zero across the horizon.
For large $B$ the support lies in $r>5M$, and the data are smooth
and compactly supported. With $B$ fixed they tend to zero in
$C_c^\infty$ as $\epsilon\to0$.

We first compute the leading coefficient for spherically symmetric
solutions. For \eqref{sharp:data} we then prove that it is positive
by comparison with a free outgoing wave.

\subsection{The leading term for spherically symmetric solutions}

Let $a=\min\{p-1,3\}$ and $\psi=r\phi$. In spherical symmetry, \eqref{wave3} gives
\begin{equation}\label{sharp:radial}
 \partial_u\partial_v\psi
 =-D\left(\frac{2M}{r^3}\psi+r^{1-p}|\psi|^{p-1}\psi\right).
\end{equation}
By \eqref{mainPt}, $|\psi|\lesssim u_+^{1-a}$ for $r\geq R$.
For fixed $u$, integration of \eqref{sharp:radial} from $u_0$ to $u$
gives $|\partial_v\psi|\lesssim_u v^{-3}+v^{1-p}$ for large $v$,
since $\psi$ vanishes on $\mathcal H_{u_0}$. Thus the radiation field
\[
 F(u)=\lim_{v\to\infty}\psi(u,v)
\]
exists and satisfies $|F(u)|\lesssim u_+^{1-a}$. We set $F=0$ for
$u<u_0$. Define
\begin{equation}\label{sharp:A}
 A=\begin{cases}
 \displaystyle\int_{\mathbb R}|F|^{p-1}F\,\dd u,&p<4,\\[9pt]
 \displaystyle\int_{\mathbb R}\big(2MF+|F|^3F\big)\,\dd u,&p=4,\\[9pt]
 \displaystyle 2M\int_{\mathbb R} F\,\dd u,&p>4.
 \end{cases}
\end{equation}
These integrals converge absolutely since $p(a-1)>1$ and the
integral of $F$ alone is used only when $a=3$.

\begin{Prop}\label{sharp:profile}
For spherically symmetric data as in Theorem~\ref{thm:pointwise-decay},
we have, uniformly for $r_0\leq r\leq 5M$ as $\tv\to\infty$,
\begin{equation}\label{sharp:near}
 \phi=-2^a A\tv^{-a}+o(\tv^{-a}).
\end{equation}
Uniformly for $r>5M$ as $u\to\infty$, we have
\begin{equation}\label{sharp:outer}
 \phi=-\frac{A}{a-1}\frac{u^{1-a}-v^{1-a}}{v-u}
       +o\big(v^{-1}u^{1-a}\big).
\end{equation}
\end{Prop}

\begin{proof}
\emph{Integration at fixed $v$.}
We first determine the leading term of $\partial_v\psi$ for $r\geq R$,
keeping the error that depends on $r$. Integrating \eqref{sharp:radial}
from $\mathcal H_{u_0}$ gives
\begin{equation}\label{sharp:incoming}
 v^a\partial_v\psi(u,v)
 =-\int_{u_0}^u \left(\frac{2MDv^a}{r^3}\psi\right)(s,v)\,\dd s
  -\int_{u_0}^u \left(Dv^a r^{1-p}|\psi|^{p-1}\psi\right)(s,v)\,\dd s.
\end{equation}
For $u_0\leq s\leq\min\{u,v/2\}$ we have $r(s,v)\simeq v$.
By \eqref{mainPt} and $a=\min\{p-1,3\}$,
\[
 \left|\frac{2MDv^a}{r^3}\psi\right|
 \lesssim v^{a-3}s_+^{1-a}\lesssim s_+^{-2},\qquad
 Dv^a r^{1-p}|\psi|^p
 \lesssim v^{a+1-p}s_+^{-p(a-1)}\lesssim s_+^{-p(a-1)}.
\]
For fixed $s$, $r(s,v)/v\to1$ and $\psi(s,v)\to F(s)$. Thus the
first integrand tends to $2MF(s)$ for $p\geq4$ and to zero otherwise.
The second tends to $|F(s)|^{p-1}F(s)$ for $p\leq4$ and to zero
otherwise. By dominated convergence this part of \eqref{sharp:incoming}
equals $-A+o(1)$ along any sequence with $u\to\infty$ and $r\geq R$.

If $u>v/2$, then on $v/2\leq s\leq u$ we have $|\phi(s,v)|\lesssim v^{-a}$.
Changing variables to $\rho=r(s,v)$, $\dd\rho=-D\,\dd s$, bounds
the remaining contribution by
\[
 C\int_r^{Cv}\big(\rho^{-2}+\rho v^{-a(p-1)}\big)\,\dd\rho
 \lesssim r^{-1}+v^{2-a(p-1)}.
\]
Since $a(p-1)>2$, we have $v^a\partial_v\psi=-A+o(1)+O(r^{-1})$
as $u\to\infty$, uniformly for $r\geq R$.

\smallskip
\noindent\emph{Integration at fixed $u$.}
We start at $v=u+u^{1/4}$ so that $r\simeq u^{1/4}$ there and
the $O(r^{-1})$ error is uniformly small along the rest of the cone.
By \eqref{mainPt}, $|\psi(u,u+u^{1/4})|\lesssim u^{1/4-a}$.
For $r\geq\sqrt u$ we therefore have
\[
 \psi(u,v)=(-A+o(1))\int_{u+u^{1/4}}^v z^{-a}\,\dd z+O(u^{1/4-a})
          =(-A+o(1))\int_u^v z^{-a}\,\dd z,
\]
since $\int_u^v z^{-a}\,\dd z\gtrsim u^{1/2-a}$.
Letting $v\to\infty$ gives
\begin{equation}\label{sharp:radiation}
 F(u)=-\frac{A}{a-1}u^{1-a}+o(u^{1-a}).
\end{equation}
For finite $v$, dividing the formula for $\psi$ by $r$ and using
$r/(v-u)\to1$ uniformly gives
\begin{equation}\label{sharp:far}
 \phi(u,v)=\big(-A+o(1)\big)
 \frac{u^{1-a}-v^{1-a}}{(a-1)(v-u)},\qquad r\geq\sqrt u .
\end{equation}

\smallskip
\noindent\emph{Integration inwards across the horizon.}
On $\mathcal S_\tau$ we start at $r=2\sqrt\tau$ so that
\eqref{sharp:far} applies and $v/u\to1$. Since $u=\tau+O(1)$,
the mean value theorem gives
$\phi(2\sqrt\tau)=(-A+o(1))\tau^{-a}$.

In spherical symmetry the angular term in \eqref{elliptic-rhs}
vanishes and $\chi(\rho/\tau)=1$ for $2M\leq\rho\leq2\sqrt\tau$ when $\tau$ is large.
On $[r_0,2M]$ the coefficients in \eqref{elliptic-op} are smooth
and $\mathcal S_\tau$ agrees with $\Sigma_\tau$. Thus
\eqref{elliptic-rhs}, \eqref{mainE} and \eqref{mainPt} give
\[
 \int_{r_0}^{2\sqrt\tau}\rho^{-2}
 \left|\partial_\rho\big(\rho(\rho-2M)\partial_\rho\phi\big)\right|^2
 \,\dd\rho\lesssim\tau^{-2a-1}+E[T\phi](\Sigma_\tau)+\tau^{-2ap}
 \lesssim\tau^{-2a-1}.
\]
By regularity, $\rho(\rho-2M)\partial_\rho\phi$ vanishes at $2M$.
Integrating from $2M$ on either side and applying Cauchy--Schwarz gives
\[
 |\partial_\rho\phi|
 \lesssim\tau^{-a-1/2}\frac{|\rho^3-(2M)^3|^{1/2}}{\rho|\rho-2M|}
 \lesssim\tau^{-a-1/2}|\rho-2M|^{-1/2}.
\]
The singularity is integrable. Hence
\[
 \sup_{r_0\leq r\leq2\sqrt\tau}|\phi(r)-\phi(2\sqrt\tau)|
 \lesssim \tau^{-a-1/2}\int_{r_0}^{2\sqrt\tau}|\rho-2M|^{-1/2}\,\dd\rho
 \lesssim \tau^{-a-1/4}.
\]
It follows that
\begin{equation}\label{sharp:inside}
 \phi=\big(-A+o(1)\big)\tau^{-a}
 \qquad\text{uniformly on }\mathcal S_\tau\cap\{r_0\leq r\leq2\sqrt\tau\}.
\end{equation}
For $r_0\leq r\leq5M$, $\tv=2\tau+R^*$ gives \eqref{sharp:near}.
For $5M<r\leq\sqrt u$ we have $r\leq2\sqrt\tau$, $\tau=u+O(1)$
and $v/u=1+O(u^{-1/2})$, so
\[
 \frac{u^{1-a}-v^{1-a}}{(a-1)(v-u)}
 =\frac1{v-u}\int_u^v z^{-a}\,\dd z=(1+o(1))\tau^{-a}.
\]
For all $v>u>0$ this average is comparable to $v^{-1}u^{1-a}$,
as seen by considering $v\leq2u$ and $v>2u$ separately.
Combining \eqref{sharp:inside} and \eqref{sharp:far} proves
\eqref{sharp:outer}.
\end{proof}

It remains to choose the data so that $A\ne0$. The two formulas
in Proposition~\ref{sharp:profile} will then give both lower bounds
in Theorem~\ref{thm:sharp} for the same solution.

\subsection{Comparison with a free outgoing wave}

For the data \eqref{sharp:data}, we compare $F$ with the radiation
field $F_0$ of a free outgoing wave. We choose $F_0\geq0$ with
$F_0\not\equiv0$, so replacing $F$ by $F_0$ in \eqref{sharp:A} gives
a positive coefficient. To estimate the error we bound $F-F_0$ in
$L^p$ and, for $p\geq4$, also in $L^1$.

Set $x=r^*$, $H=-\partial_x^2+V_0$, $V_0(x)=2MD/r^3$ and $W_p(x)=Dr^{1-p}$,
where $r=r(x)$. Since $\partial_u\partial_v=\partial_t^2-\partial_x^2$,
\eqref{sharp:radial} leads to the Cauchy problem
\begin{equation}\label{sharp:line}
 \begin{cases}
 \partial_t^2\psi+H\psi=-W_p|\psi|^{p-1}\psi,
    & t>0,\quad x\in\mathbb R,\\[3pt]
 \psi(0,x)=\epsilon h(x-B),\quad
 \partial_t\psi(0,x)=-\epsilon h'(x-B), & x\in\mathbb R.
 \end{cases}
\end{equation}
For comparison, let
\[
 P(t,x)=\epsilon h(x-t-B).
\]
Then $P$ is a purely outgoing solution of the one-dimensional free wave
equation. It has the same Cauchy data as $\psi$ in \eqref{sharp:line}.
Since $x-t=-2u$, its radiation field is $F_0(u)=\epsilon h(-2u-B)$.

For \eqref{sharp:line}, conservation of energy bounds $\partial_x\psi$
and $\partial_t\psi$ in $L^2$. Integrating in $t$ bounds $\psi$ in
$H^1$ on finite time intervals, so the one-dimensional Sobolev
inequality allows us to continue the solution for all $t\geq0$.

To check that \eqref{sharp:line} gives the data \eqref{sharp:data},
note that $\tv=t$ for $r\geq5M/2$. For $2M<r<5M/2$ on
$\widetilde\Sigma_0$ we have
\[
 t=\lambda(r)-x\geq0,\qquad x+t=\lambda(r)\leq\lambda(5M/2)<B.
\]
The data vanish on $[x-t,x+t]$ since they are supported in $[B,B+1]$.
By finite speed of propagation, $\psi$ vanishes near these points.
Thus $(\psi,\partial_t\psi)=r(\phi_0,\phi_1)$ on
$\widetilde\Sigma_0\cap\{r>2M\}$. Uniqueness gives $\psi=r\phi$
for $r>2M$ and $\tv\geq0$.

The difference $w=\psi-P$ has zero initial data and satisfies
\[
 \partial_t^2 w+Hw=-V_0P-W_p|\psi|^{p-1}\psi .
\]
We need estimates in time that are uniform in $x$, since we will
let $x\to\infty$ along $t=x+2u$.

\begin{Lem}\label{sharp:linear}
Let $S>0$ and let $G$ be continuous and compactly supported on
$[0,S]\times\mathbb R$. If $\partial_t^2 w+Hw=G$ with zero data
at $t=0$, then for $1\leq q<\infty$,
\begin{equation}\label{sharp:forced}
 \sup_{x\in\mathbb R}\|w(\cdot,x)\|_{L^q(0,S)}
 \leq C_q\int_{\mathbb R}(1+|y|)^{1/q}
               \|G(\cdot,y)\|_{L^1(0,S)}\,\dd y ,
\end{equation}
where $C_q$ depends only on $M$ and $q$.
\end{Lem}

\begin{proof}
Let $K(t;x,y)$ be the kernel of $\sin(t\sqrt H)/\sqrt H$.
By Duhamel's formula, Young's convolution inequality in time and interpolation,
it suffices to show that
\[
 \|K(\cdot;x,y)\|_{L^\infty(0,\infty)}\lesssim1,\qquad
 \|K(\cdot;x,y)\|_{L^1(0,\infty)}\lesssim1+|y|.
\]

\smallskip
\noindent\emph{The spectral representation.}
Since $V_0\geq0$ and $\int_{\mathbb R}(1+|x|)V_0(x)\,\dd x<\infty$,
$H$ has purely absolutely continuous spectrum $[0,\infty)$.
We use \cite[Sections~2--3]{EKMT:dispersion} with the numbering
of arXiv:1411.0021v2. Let $f_\pm(x,k)=e^{\pm ikx}m_\pm(x,k)$ solve
$Hf_\pm=k^2f_\pm$, with $m_\pm(x,k)\to1$ as $x\to\pm\infty$.
For fixed $x,y$ define the Wronskian $\mathfrak w$ and the function $b$ by
\[
 \mathfrak w(k)=f_- \partial_x f_+ - f_+\partial_x f_-,
 \qquad b(k)=m_-(\min\{x,y\},k)m_+(\max\{x,y\},k)
                 \frac{2ik}{\mathfrak w(k)} .
\]
With $d=|x-y|$ and $\zeta^\vee(z)=(2\pi)^{-1}\int_{\mathbb R}
e^{ikz}\zeta(k)\,\dd k$, we apply the spectral theorem as in the
derivation of \cite[(3.2)]{EKMT:dispersion}, using the multiplier
$\sin(t\sqrt{\lambda})/\sqrt{\lambda}$. This gives
\[
 \begin{aligned}
 K(t;x,y)&=\frac1{2\pi}\int_{\mathbb R}
       e^{ikd}\frac{\sin(tk)}{k}\,b(k)\,\dd k\\
 &=\tfrac12 b^\vee([d-t,d+t])
 =\frac{(b/k)^\vee(d+t)-(b/k)^\vee(d-t)}{2i}.
 \end{aligned}
\]
Here we used $\sin(tk)/k=\tfrac12\int_{-t}^t e^{ikz}\,\dd z$
and the exponential formula for the sine. Inserting $e^{-\eta k^2}$
and letting $\eta\downarrow0$ justifies these identities in distributions,
hence for almost every $t>0$. The two expressions give the $L^\infty$
and $L^1$ estimates once we prove
\[
 \|b^\vee\|_{\mathrm{TV}}\lesssim1,\qquad
 \|(b/k)^\vee\|_1\lesssim1+|y|.
\]
Here $\|\cdot\|_{\mathrm{TV}}$ is the total variation norm of a measure,
and $\|\cdot\|_q$ denotes the $L^q(\mathbb R)$ norm.

\smallskip
\noindent\emph{Bounds for the inverse Fourier transforms.}
The first estimate follows from the uniform $L^1$ bound for
$(b-1)^\vee$ in \cite[Lemma~2.3]{EKMT:dispersion}.
For the second, $\partial_x r=D$ and $\partial_x^2r=V_0r$ give
\[
 m_-(x,0)=\frac{r}{2M},\qquad
 m_+(x,0)=-\frac{r}{2M}\log D,\qquad
 \mathfrak w(0)=-\frac1{2M}.
\]
Since $\mathfrak w(0)\ne0$, Step~i of the proof of
\cite[Theorem~2.1]{EKMT:dispersion} gives $(1/\mathfrak w)^\vee\in L^1$.
Indeed, for $\nu(k)=(ik-1)^{-1}$ that proof shows that
$(1/(\nu\mathfrak w))^\vee$ is a finite measure, and $\nu^\vee\in L^1$.

To bound the other two factors of $b/k$, iterate
\[
 m_\pm(x,k)=1+\int_0^\infty V_0(x\pm z)m_\pm(x\pm z,k)
            \int_0^z e^{2ik\ell}\,\dd\ell\,\dd z .
\]
Since $V_0\geq0$, each term is the Fourier transform of a positive
measure. Ordering the integration variables bounds the $n$th mass by
$\big(\int_0^\infty zV_0(x\pm z)\,\dd z\big)^n/n!$.
Thus $\|m_\pm(x,\cdot)^\vee\|_{\mathrm{TV}}=m_\pm(x,0)$ and
\[
 \|(b/k)^\vee\|_1
 \leq 2\|(1/\mathfrak w)^\vee\|_1\,
 m_-(\min\{x,y\},0)m_+(\max\{x,y\},0)
 \lesssim 1+|y|.
\]
Indeed $m_-(z,0)\lesssim1+\max\{z,0\}$ and
$m_+(z,0)\lesssim1+\max\{-z,0\}$, so at most one factor grows
and its argument then has absolute value at most $|y|$.
\end{proof}

Apply Lemma~\ref{sharp:linear} with $G=-V_0P-W_p|\psi|^{p-1}\psi$.
For $X_S=\sup_x\|\psi(\cdot,x)\|_{L^p(0,S)}$ we have
\[
 \|P(\cdot,y)\|_{L^1(0,S)}
 \leq\epsilon\|h\|_1\,\mathbf 1_{\{y\geq B\}},\qquad
 \int_0^S|\psi(t,y)|^p\,\dd t\leq X_S^p .
\]
Thus, with constants independent of $S$, $B$ and $\epsilon$, we have
\begin{align}
 \sup_x\|(\psi-P)(\cdot,x)\|_{L^q(0,S)}
 &\lesssim \epsilon\int_B^\infty(1+y)^{1/q}V_0(y)\,\dd y
 +X_S^p\int_{\mathbb R}(1+|y|)^{1/q}W_p(y)\,\dd y \notag\\*
 &\lesssim \epsilon B^{1/q-2}+X_S^p \qquad (p>2+1/q).\label{sharp:compare}
\end{align}
Here $V_0(y)=O(y^{-3})$ and $W_p(y)=O(y^{1-p})$ at $+\infty$, and
$W_p$ decays exponentially at $-\infty$. Since $p>1+\sqrt2$,
we can take $q=p$, and also $q=1$ when $p\geq4$.

Taking $q=p$ gives $X_S\leq C\epsilon+CX_S^p$ uniformly in $S$ and
large $B$. By finite speed of propagation and local boundedness, $X_S$ is
continuous with $X_0=0$, so $X_S\leq2C\epsilon$ for all $S$ and
sufficiently small $\epsilon$.

Let $S\to\infty$ in \eqref{sharp:compare} and extend $\psi-P$ by zero
for $t<0$. At fixed $x$, $t=x+2u$ and $\dd t=2\,\dd u$.
For $u<u_0$ and $t\geq0$, both $\psi$ and $P$ vanish by finite
speed of propagation since $x-t=-2u>R^*>B+1$. Fatou's lemma gives
\begin{equation}\label{sharp:error}
 \|F-F_0\|_{L^q(\mathbb R)}
 \leq 2^{-1/q}\liminf_{x\to\infty}
 \|(\psi-P)(\cdot,x)\|_{L^q(0,\infty)}
 \lesssim\epsilon B^{1/q-2}+\epsilon^p
\end{equation}
for $q=p$ and, when $p\geq4$, also for $q=1$.

\subsection{Nonvanishing of the leading coefficient}

\begin{proof}[Proof of Theorem~\ref{thm:sharp}]
To prove $A>0$ in \eqref{sharp:A}, we estimate the two integrals
together. Take $q=p$ if $p<4$, $q=1$ if $p>4$, and both values
if $p=4$. For $q=1$ we read $|F|^{q-1}F$ as $F$. Since
$F_0(u)=\epsilon h(-2u-B)\geq0$, we have
$\int F_0^q\,\dd u=\tfrac12\epsilon^q\int h^q\,\dd x$.
By \eqref{sharp:error}, $\|F\|_q+\|F_0\|_q\lesssim\epsilon$.
H\"older's inequality gives
\begin{align*}
 \left|\int_{\mathbb R}|F|^{q-1}F\,\dd u
          -\frac{\epsilon^q}{2}\int_{\mathbb R}h^q\,\dd x\right|
 &\leq q\big(\|F\|_q+\|F_0\|_q\big)^{q-1}\|F-F_0\|_q\\
 &\lesssim\epsilon^q\big(B^{1/q-2}+\epsilon^{p-1}\big).
\end{align*}
For $q=1$ the first bound is just the triangle inequality.
Fix $B$ large and then take $\epsilon>0$ sufficiently small. For each
required $q$ we obtain
\[
 \int_{\mathbb R}|F|^{q-1}F\,\dd u
 \geq\frac{\epsilon^q}{4}\int_{\mathbb R}h^q\,\dd x>0.
\]
Thus $A>0$ in all cases, including $p=4$ where both terms are
positive. Proposition~\ref{sharp:profile} gives both lower bounds
for the same solution, and the data \eqref{sharp:data} tend to zero
in $C_c^\infty$ as $\epsilon\to0$ with $B$ fixed.
\end{proof}

\section*{Appendix}
\begin{proof}[Proof of Lemma~\ref{Equ-of-phi12}]
For $D=1-\mu$, the Schwarzschild metric
\begin{equation}\label{Sch}
 g=-D\,\dd t^2+D^{-1}\,\dd r^2+r^2\,\dd\omega^2
\end{equation}
gives, with $\partial_{r^*}=D\partial_r$ at fixed $t$ and $\omega$,
\begin{align}
 \Box_g&=-D^{-1}\partial_t^2+D\partial_r^2
       +\frac{2-\mu}{r}\partial_r+\frac{1}{r^2}\Delta_{S^2}\label{wave1}\\
 &=-D^{-1}\partial_t^2+D^{-1}\partial_{r^*}^2
       +\frac2r\partial_{r^*}+\frac{1}{r^2}\Delta_{S^2}.\label{wave2}
\end{align}
This gives \eqref{wave3} since $L=\partial_t+\partial_{r^*}$ and $\Lb=\partial_t-\partial_{r^*}$.

Write $\mathcal C\psi=\frac rD L(r\psi)$, so that
$\Phi_1=\mathcal C\phi$ and $\Phi_2=\mathcal C\Phi_1$.
Since $\Lb(r^2/D)=-r(2-3\mu)/D$,
\[
 \Lb(r\mathcal C\psi)=-(2-3\mu)\mathcal C\psi
                     +\frac{r^2}{D}\Lb L(r\psi).
\]
Apply $-\frac rD L$ and use \eqref{wave3}. The angular Laplacian
commutes with $\mathcal C$, and $[\mathcal C,\mu]=-r\mu$. Hence
\begin{equation}
 r^2\Box_g\mathcal C\psi
 =\frac rD L\big((2-3\mu)\mathcal C\psi\big)
   -r\mu\psi+\mathcal C(r^2\Box_g\psi).
\end{equation}
With $\src_0=|\phi|^{p-1}\phi$, the product rule gives
\[
 \mathcal C(r^k \src_0)=p r^k|\phi|^{p-1}\Phi_1+(k+1-p)r^{k+1}\src_0.
\]
Taking $\psi=\phi$ and $k=2$ proves \eqref{phi1}.

Next take $\psi=\Phi_1$. Expanding \eqref{phi1} gives
\[
 r^2\Box_g\Phi_1=\frac{2-3\mu}{r}\Phi_2+(6\mu-2)\Phi_1-r\mu\phi
             +p r^2|\phi|^{p-1}\Phi_1+(3-p)r^3 \src_0.
\]
Using $\mathcal C(fw)=f\mathcal Cw+\frac{r^2}{D}(Lf)w$ and the
formula for $\mathcal C(r^3 \src_0)$, we find
\begin{align*}
 \mathcal C\left(\frac{2-3\mu}{r}\Phi_2+(6\mu-2)\Phi_1-r\mu\phi\right)
 &=\frac rD L\big((2-3\mu)\Phi_2\big)+(6\mu-2)\Phi_2-7r\mu\Phi_1,\\
 \mathcal C\big(r^2|\phi|^{p-1}\Phi_1\big)
 &=r^2|\phi|^{p-1}\Phi_2+(p-1)r^2|\phi|^{p-3}\phi\Phi_1^2\\
 &\quad +(3-p)r^3|\phi|^{p-1}\Phi_1 .
\end{align*}
Thus the nonlinear terms sum to $r^2\src_2$ and
\[
 r^2\Box_g\Phi_2=\frac{2r}{D}L\big((2-3\mu)\Phi_2\big)
                  +(6\mu-2)\Phi_2-8r\mu\Phi_1+r^2\src_2,
\]
which is \eqref{phi2}.

Finally \eqref{wave3} gives
\[
 \Lb\left(\frac Dr\mathcal C\psi\right)
 =\frac Dr\big(\Delta_{S^2}\psi-\mu\psi-r^2\Box_g\psi\big).
\]
For $\psi=\phi$ we project directly onto degrees zero and one.
For $\psi=\Phi_1$ we use \eqref{phi1} and multiply by $D/r^2$.
Since $\Lb(D/r^2)=(2-3\mu)D/r^3$, the terms in $\Phi_2$ cancel, giving
\[
 \Lb\left(\frac{D^2}{r^3}\Phi_2\right)
 =\frac{D^2}{r^3}\big(\Delta_{S^2}\Phi_1+(2-7\mu)\Phi_1-r^2\src_1\big).
\]
The eigenvalues $0$ and $-2$ of $\Delta_{S^2}$ give
\eqref{lbp0phi1}--\eqref{lbp1phi2}.
\end{proof}

\section*{Use of generative AI}
The proof of sharpness in Section~\ref{sec:sharpness} is based largely on
ideas suggested by OpenAI Codex. We also used Codex to help draft that
section. In the rest of the paper, we used it to check the arguments
and notation and to improve the exposition and formatting. We take
full responsibility for the contents of the paper.

  {\footnotesize%
  \addvspace{\medskipamount}
  \textsc{School of Mathematical Sciences, Shenzhen University, Guangdong, China} \par
  \textit{E-mail address}: \texttt{meihe@szu.edu.cn}

  \addvspace{\medskipamount}
  \textsc{School of Mathematical Sciences, Peking University, Beijing, China} \par
  \textit{E-mail address}: \texttt{jnwdyi@pku.edu.cn} \par

  \addvspace{\medskipamount}
  \textsc{Beijing International Center for Mathematical Research, Peking University, Beijing, China} \par
  \textit{E-mail address}: \texttt{shiwuyang@math.pku.edu.cn}
  }


\begin{thebibliography}{10}
\small
\setlength{\itemsep}{1.5pt plus 0.5pt minus 1.5pt}
\bibitem{Alinhac:multiplier2009}
S.~Alinhac.
\newblock Energy multipliers for perturbations of the Schwarzschild metric.
\newblock {\em Comm. Math. Phys.}, 288(1):199--224, 2009.

\bibitem{Blue16:Max:Schwarz}
L.~Andersson, T.~B\"{a}ckdahl, and P.~Blue.
\newblock Decay of solutions to the {M}axwell equation on the {S}chwarzschild
  background.
\newblock {\em Classical Quantum Gravity}, 33(8):085010, 20, 2016.

\bibitem{Blue:hiddensymmetry}
L.~Andersson and P.~Blue.
\newblock Hidden symmetries and decay for the wave equation on the {K}err
  spacetime.
\newblock {\em Ann. of Math. (2)}, 182(3):787--853, 2015.

\bibitem{Blue:energybound:smallKerr}
L.~Andersson and P.~Blue.
\newblock Uniform energy bound and asymptotics for the {M}axwell field on a
  slowly rotating {K}err black hole exterior.
\newblock {\em J. Hyperbolic Differ. Equ.}, 12(4):689--743, 2015.

\bibitem{Blue13:decay:trap}
L.~Andersson, P.~Blue, and J.~Nicolas.
\newblock A decay estimate for a wave equation with trapping and a complex
  potential.
\newblock {\em Int. Math. Res. Not. IMRN}, (3):548--561, 2013.

\bibitem{Blue20:linGra:Schwarz}
L.~Andersson, P.~Blue, and J.~Wang.
\newblock Morawetz estimate for linearized gravity in {S}chwarzschild.
\newblock {\em Ann. Henri Poincar\'{e}}, 21(3):761--813, 2020.

\bibitem{stefanos18:vector}
Y.~Angelopoulos, S.~Aretakis, and D.~Gajic.
\newblock A vector field approach to almost-sharp decay for the wave equation
  on spherically symmetric, stationary spacetimes.
\newblock {\em Ann. PDE}, 4(2):Paper No. 15, 120, 2018.

\bibitem{Stefanos18:Latetime}
Y.~Angelopoulos, S.~Aretakis, and D.~Gajic.
\newblock Late-time asymptotics for the wave equation on spherically symmetric,
  stationary spacetimes.
\newblock {\em Adv. Math.}, 323:529--621, 2018.

\bibitem{Blue08:Max:Schwarz}
P.~Blue.
\newblock Decay of the {M}axwell field on the {S}chwarzschild manifold.
\newblock {\em J. Hyperbolic Differ. Equ.}, 5(4):807--856, 2008.

\bibitem{Blue03:ILD:Schwarz}
P.~Blue and A.~Soffer.
\newblock Semilinear wave equations on the {S}chwarzschild manifold. {I}.
  {L}ocal decay estimates.
\newblock {\em Adv. Differential Equations}, 8(5):595--614, 2003.

\bibitem{Blue05:spin2:Schwarz}
P.~Blue and A.~Soffer.
\newblock The wave equation on the {S}chwarzschild metric. {II}. {L}ocal decay
  for the spin-2 {R}egge--{W}heeler equation.
\newblock {\em J. Math. Phys.}, 46(1):012502, 9, 2005.

\bibitem{BlueSofferErrata}
P.~Blue and A.~Soffer.
\newblock Errata for ``Global existence and scattering for the nonlinear
  Schr\"odinger equation on Schwarzschild manifolds'',
  ``Semilinear wave equations on the Schwarzschild manifold I:
  Local decay estimates'', and ``The wave equation on the Schwarzschild
  metric II: Local decay for the spin 2 Regge Wheeler equation''.
\newblock arXiv:gr-qc/0608073, 2006.

\bibitem{Blue07:Mor:NLW:Sch}
P.~Blue and A.~Soffer.
\newblock A space-time integral estimate for a large data semi-linear wave
  equation on the {S}chwarzschild manifold.
\newblock {\em Lett. Math. Phys.}, 81(3):227--238, 2007.

\bibitem{Blue06:semiNLW:Schwarz}
P.~Blue and J.~Sterbenz.
\newblock Uniform decay of local energy and the semi-linear wave equation on
  {S}chwarzschild space.
\newblock {\em Comm. Math. Phys.}, 268(2):481--504, 2006.

\bibitem{Klainerman93:Mink}
D.~Christodoulou and S.~Klainerman.
\newblock The global nonlinear stability of the Minkowski space,
  {\em Princeton Mathematical Series}, 41,
\newblock Princeton University Press, Princeton, NJ, 1993.

\bibitem{Igor19:decay:Teuko:smKerr}
M.~Dafermos, G.~Holzegel, and I.~Rodnianski.
\newblock Boundedness and decay for the {T}eukolsky equation on {K}err
  spacetimes {I}: {T}he case {$|a|\ll M$}.
\newblock {\em Ann. PDE}, 5(1):Paper No. 2, 118, 2019.

\bibitem{Igor19:linStab:Schwarz}
M.~Dafermos, G.~Holzegel, and I.~Rodnianski.
\newblock The linear stability of the {S}chwarzschild solution to gravitational
  perturbations.
\newblock {\em Acta Math.}, 222(1):1--214, 2019.

\bibitem{Dafermos21:Stab:Schwarz}
M.~Dafermos, G.~Holzegel, I.~Rodnianski, and M.~Taylor.
\newblock The non-linear stability of the Schwarzschild family of black
  holes.
\newblock arXiv:2104.08222, 2021.

\bibitem{Dafermos22:qusilinear}
M.~Dafermos, G.~Holzegel, I.~Rodnianski, and M.~Taylor.
\newblock Quasilinear wave equations on asymptotically flat spacetimes with applications to Kerr black holes.
\newblock {\em Anal. PDE}, 19(5):909--1028, 2026.

\bibitem{dafermos-nws-2005}
M.~Dafermos and I.~Rodnianski.
\newblock Small-amplitude nonlinear waves on a black hole background.
\newblock {\em J. Math. Pures Appl. (9)}, 84(9):1147--1172, 2005.

\bibitem{Dafermos-note}
M.~Dafermos and I.~Rodnianski.
\newblock A note on energy currents and decay for the wave
equation on a Schwarzschild background.
\newblock arXiv:0710.0171, 2007.

\bibitem{dafermos-redshift}
M.~Dafermos and I.~Rodnianski.
\newblock The red-shift effect and radiation decay on black hole spacetimes.
\newblock {\em Comm. Pure Appl. Math.}, 62(7):859--919, 2009.

\bibitem{newapp}
M.~Dafermos and I.~Rodnianski.
\newblock A new physical-space approach to decay for the wave equation with
  applications to black hole spacetimes.
\newblock In {\em X{VI}th {I}nternational {C}ongress on {M}athematical
  {P}hysics}, pages 421--432. World Sci. Publ., Hackensack, NJ, 2010.

\bibitem{Igor11:bd:smallKerr}
M.~Dafermos and I.~Rodnianski.
\newblock A proof of the uniform boundedness of solutions to the wave equation
  on slowly rotating {K}err backgrounds.
\newblock {\em Invent. Math.}, 185(3):467--559, 2011.

\bibitem{Igor:wave:kerr:ful}
M.~Dafermos, I.~Rodnianski, and Y.~Shlapentokh-Rothman.
\newblock Decay for solutions of the wave equation on {K}err exterior
  spacetimes {III}: {T}he full subextremal case {$|a|<M$}.
\newblock {\em Ann. of Math. (2)}, 183(3):787--913, 2016.

\bibitem{Soffer11:Price:Schwarz}
R.~Donninger, W.~Schlag, and A.~Soffer.
\newblock A proof of {P}rice's law on {S}chwarzschild black hole manifolds for
  all angular momenta.
\newblock {\em Adv. Math.}, 226(1):484--540, 2011.

\bibitem{EKMT:dispersion}
I.~E. Egorova, E.~A. Kopylova, V.~A. Marchenko, and G.~Teschl.
\newblock Dispersion estimates for one-dimensional {S}chr\"odinger and
  {K}lein--{G}ordon equations revisited.
\newblock {\em Russian Math. Surveys}, 71(3):391--415, 2016.

\bibitem{GajicKehrberger25:tails}
D.~Gajic and L.~Kehrberger.
\newblock Linear and nonlinear late-time tails on dynamical black hole
  spacetimes via time integrals.
\newblock arXiv:2511.23242, 2025.

\bibitem{Hintz:price}
P.~Hintz.
\newblock A sharp version of {P}rice's law for wave decay on asymptotically flat spacetimes.
\newblock {\em Comm. Math. Phys.}, 389(1):491--542, 2022.

\bibitem{Jinhua22:NW:Schwarz}
S.~Huo and J.~Wang.
\newblock A large data theory for nonlinear wave on the {S}chwarzschild
  background.
\newblock {\em J. Differential Equations}, 335:120--200, 2022.

\bibitem{Wald87:Schwarz}
B.~Kay and R.~Wald.
\newblock Linear stability of {S}chwarzschild under perturbations which are
  nonvanishing on the bifurcation {$2$}-sphere.
\newblock {\em Classical Quantum Gravity}, 4(4):893--898, 1987.

\bibitem{Klainerman2020:polarized}
S.~Klainerman and J.~Szeftel.
\newblock Global nonlinear stability of Schwarzschild spacetime under
  polarized perturbations,
  {\em Annals of Mathematics Studies}, 210,
\newblock Princeton University Press, Princeton, NJ, 2020.

\bibitem{Klainerman2023:small}
S.~Klainerman and J.~Szeftel.
\newblock Kerr stability for small angular momentum.
\newblock {\em Pure Appl. Math. Q.}, 19(3):791--1678, 2023.

\bibitem{Klainerman22:Stab:Kerr}
S.~Klainerman and J.~Szeftel.
\newblock {Brief introduction to the nonlinear stability of Kerr}.
\newblock {\em Pure Appl. Math. Q.}, 20(4):1721--1761, 2024.

\bibitem{Lai23:Strauss:Schwarz}
N.~Lai and Y.~Zhou.
\newblock Blow-up and lifespan estimate to a nonlinear wave equation in
  {S}chwarzschild spacetime.
\newblock {\em J. Math. Pures Appl. (9)}, 173:172--194, 2023.

\bibitem{Sogge14:Strauss:Kerr}
H.~Lindblad, J.~Metcalfe, C.~Sogge, M.~Tohaneanu, and C.~Wang.
\newblock The {S}trauss conjecture on {K}err black hole backgrounds.
\newblock {\em Math. Ann.}, 359(3-4):637--661, 2014.

\bibitem{Mihai18:NW:Schwarz}
H.~Lindblad and M.~Tohaneanu.
\newblock Global existence for quasilinear wave equations close to
  {S}chwarzschild.
\newblock {\em Comm. Partial Differential Equations}, 43(6):893--944, 2018.

\bibitem{Mihai20:ILE:Kerr:p}
H.~Lindblad and M.~Tohaneanu.
\newblock A local energy estimate for wave equations on metrics asymptotically
  close to {K}err.
\newblock {\em Ann. Henri Poincar\'{e}}, 21(11):3659--3726, 2020.

\bibitem{looi-nw}
S.~Looi and H.~Xiong.
\newblock Asymptotic expansions for semilinear waves on asymptotically
  flat spacetimes.
\newblock {\em Anal. Math. Phys.}, 16(5):Paper No. 119, 62, 2026.

\bibitem{improvLuk}
J.~Luk.
\newblock Improved decay for solutions to the linear wave equation on a
  {S}chwarzschild black hole.
\newblock {\em Ann. Henri Poincar\'e}, 11(5):805--880, 2010.

\bibitem{Luk13:NW:Kerr}
J.~Luk.
\newblock The null condition and global existence for nonlinear wave equations
  on slowly rotating {K}err spacetimes.
\newblock {\em J. Eur. Math. Soc. (JEMS)}, 15(5):1629--1700, 2013.

\bibitem{LukOh24:tails}
J.~Luk and S.-J.~Oh.
\newblock Late time tail of waves on dynamic asymptotically flat spacetimes
  of odd space dimensions.
\newblock arXiv:2404.02220, 2024.

\bibitem{Masy21:Price:spins}
S.~Ma and L.~Zhang.
\newblock Price's law for spin fields on a {S}chwarzschild background.
\newblock {\em Ann. PDE}, 8(2):Paper No. 25, 100, 2022.

\bibitem{Tataru10:Strich:Schwarz}
J.~Marzuola, J.~Metcalfe, D.~Tataru, and M.~Tohaneanu.
\newblock Strichartz estimates on {S}chwarzschild black hole backgrounds.
\newblock {\em Comm. Math. Phys.}, 293(1):37--83, 2010.

\bibitem{Mei-Wei-Yang:SW:Sch}
H.~Mei, D.~Wei, and S.~Yang.
\newblock Asymptotic decay for defocusing semilinear wave equations on
{S}chwarzschild spacetimes.
\newblock {\em Ann. Henri Poincar\'e}, 27(1):143--185, 2026.

\bibitem{Tataru20:ILE:nontrap}
J.~Metcalfe, J.~Sterbenz, and D.~Tataru.
\newblock Local energy decay for scalar fields on time dependent non-trapping
  backgrounds.
\newblock {\em Amer. J. Math.}, 142(3):821--883, 2020.

\bibitem{Tataru12:Strichartz:par}
J.~Metcalfe and D.~Tataru.
\newblock Global parametrices and dispersive estimates for variable coefficient
  wave equations.
\newblock {\em Math. Ann.}, 353(4):1183--1237, 2012.

\bibitem{Tataru12:price}
J.~Metcalfe, D.~Tataru, and M.~Tohaneanu.
\newblock Price's law on nonstationary space-times.
\newblock {\em Adv. Math.}, 230(3):995--1028, 2012.

\bibitem{Morawetz68:KG}
C.~S. Morawetz.
\newblock Time decay for the nonlinear Klein--Gordon equation.
\newblock {\em Proc.~Roy.~Soc.~London Ser.~A}, 306(1486):291--296, 1968.

\bibitem{Georgios16:rp}
G.~Moschidis.
\newblock The {$r^p$}-weighted energy method of {D}afermos and {R}odnianski in
  general asymptotically flat spacetimes and applications.
\newblock {\em Ann. PDE}, 2(1):Art. 6, 194, 2016.

\bibitem{price72:redshift}
R.~Price.
\newblock Nonspherical perturbations of relativistic gravitational collapse.
  {I}. {S}calar and gravitational perturbations.
\newblock {\em Phys. Rev. D (3)}, 5:2419--2438, 1972.

\bibitem{Jan15:GauB}
J.~Sbierski.
\newblock Characterisation of the energy of {G}aussian beams on {L}orentzian
  manifolds: with applications to black hole spacetimes.
\newblock {\em Anal. PDE}, 8(6):1379--1420, 2015.

\bibitem{Volker13:LSchw}
V.~Schlue.
\newblock Decay of linear waves on higher-dimensional {S}chwarzschild black
  holes.
\newblock {\em Anal. PDE}, 6(3):515--600, 2013.

\bibitem{Tataru15:ILE:Maxwell:Schwarz}
J.~Sterbenz and D.~Tataru.
\newblock Local energy decay for {M}axwell fields {P}art {I}: {S}pherically
  symmetric black-hole backgrounds.
\newblock {\em Int. Math. Res. Not. IMRN}, (11):3298--3342, 2015.

\bibitem{Tataru13:localdecay}
D.~Tataru.
\newblock Local decay of waves on asymptotically flat stationary space-times.
\newblock {\em Amer. J. Math.}, 135(2):361--401, 2013.

\bibitem{Mihai11:ILE:Kerr}
D.~Tataru and M.~Tohaneanu.
\newblock A local energy estimate on {K}err black hole backgrounds.
\newblock {\em Int. Math. Res. Not. IMRN}, (2):248--292, 2011.

\bibitem{Mihai12:Strichartz:Kerr}
M.~Tohaneanu.
\newblock Strichartz estimates on {K}err black hole backgrounds.
\newblock {\em Trans. Amer. Math. Soc.}, 364(2):689--702, 2012.

\bibitem{Mihai22:NW:Kerr}
M.~Tohaneanu.
\newblock Pointwise decay for semilinear wave equations on {K}err spacetimes.
\newblock {\em Lett. Math. Phys.}, 112(1):Paper No. 6, 30, 2022.

\bibitem{wei-yang:NLW:ptdecay:smallpower}
D.~Wei and S.~Yang.
\newblock On the defocusing semilinear wave equations in three space dimension with small power.
\newblock {\em Int. Math. Res. Not. IMRN}, (24):19501--19526, 2022.

\bibitem{yang:scattering:NLW}
S.~Yang.
\newblock Global behaviors of defocusing semilinear wave equations.
\newblock {\em Ann. Sci. \'{E}c. Norm. Sup\'{e}r. (4)}, 55(2):405--428, 2022.

\bibitem{yang:NLW:ptdecay:3D}
S.~Yang.
\newblock Pointwise decay for semilinear wave equations in {$\mathbb{R}^{1 + 3}$}.
\newblock {\em J. Funct. Anal.}, 283(2):Paper No. 109486, 59, 2022.

\end{thebibliography}
\end{document}